\documentclass[10pt,b5paper]{article}
\usepackage[T1]{fontenc}
\usepackage[utf8]{inputenc}
\usepackage[english]{babel}
\usepackage{amssymb,amsthm,amsmath}
\usepackage{lmodern}
\usepackage{booktabs}
\usepackage{geometry}
\usepackage[hidelinks]{hyperref}
\newtheorem{theorem}{Theorem}
\newtheorem{proposition}[theorem]{Proposition}
\newtheorem{lemma}[theorem]{Lemma}

\newtheorem*{thmA}{Theorem A}
\newtheorem*{propB}{Proposition B}
\theoremstyle{remark}\newtheorem*{remark}{Remark}
\newtheorem{nremark}[theorem]{Remark}
\let\a\alpha \let\b\beta \let\s\sigma
\newcommand{\Gam}{\Gamma}
\newcommand{\dd}{\operatorname{d}}
\newcommand{\re}{\operatorname{Re}}
\newcommand{\im}{\operatorname{Im}}
\DeclareMathOperator*{\K}{K}   

\title{Spectral measures of the Wallis power function continued fraction}
\author{Neven Elezovi\'c\\[1ex]
\small Faculty of Electrical Engineering and Computing, University of Zagreb\\
\small Unska 3, 10000 Zagreb, Croatia\\
\small \texttt{neven.elezovic@fer.hr}}
\date{\today}

\begin{document}
\maketitle

\begin{abstract}\noindent
In its intrinsic variables the Wallis power function
$F(x,t,s)=[\Gamma(x+t)/\Gamma(x+s)]^{1/(t-s)}$ is a function $\Phi(w,\beta)$ of one
parameter $\beta$.  For every $\beta>0$ its symmetric continued fraction
$w+c_1/(w+c_2/(w+\cdots))$ has an explicit, strictly positive spectral density.  Here the
orthogonal polynomials of this measure are studied.  For every $\beta>0$ the reciprocal
$1/\Phi$ is the Stieltjes transform of an explicit, decreasing probability density whose
recurrence coefficients are all the $c_k(\beta)$, and $c_k(\beta)\sim k^2/16$ by the
Lubinsky--Mhaskar--Saff theorem.  As $\beta\to\infty$, $\Phi/w$ tends to an elementary
function, which generates the leading $\beta$-coefficients of the moments and is the
Stieltjes transform of an explicit limit law on $[-\frac12,\frac12]$; the rescaled
coefficients $c_k(\beta)/(4\beta)$ converge to its recurrence coefficients.  On the ladder
$|t-s|=1/m$ the density is an elementary factor times $|\Gamma(\beta_1+i\sigma)|^{2m}$.  At
$m=2$ and $m=3$ the paper gives new proofs, from the measure, of known results: Brouncker's
case (Khrushchev, Masson) and the cube recurrence of Cao, Tanigawa and Zhai at $\beta=2/9$,
through Wilson polynomials in $\sigma^2$.  A description of the singularities of the density
shows that the measure is of Meixner--Pollaczek or continuous Hahn type in $\sigma$ only at
the Brouncker point, and that beyond $m=3$ the ladder measures are not Wilson measures.
\end{abstract}

\medskip\noindent
{\small\textit{2020 Mathematics Subject Classification:} 42C05, 33B15, 30B70, 33C45, 44A60.\\
\textit{Keywords:} Wallis power function, gamma function, continued fraction, orthogonal polynomials,
spectral measure, Freud weight, Wilson polynomials, Brouncker's continued fraction.}

\section{Introduction}\label{sec:intro}
For real $t,s$ the Wallis power function is
\[
 F(x,t,s)=\Big[\frac{\Gam(x+t)}{\Gam(x+s)}\Big]^{1/(t-s)} .
\]
In the shifted variable $w=x+\tfrac12(t+s-1)$ it depends only on
$\b=\tfrac14[1-(t-s)^2]$, and we write it as $\Phi(w,\b)$ \cite{BE034}.  The same
formula defines a real function for complex conjugate $t,s$, which corresponds to
$\b>\tfrac14$.  The function with the general exponent $1/(t-s)$ first appeared in
\cite{EGP}, where the best bounds of the form $x+c$ in Gautschi's inequality were found;
for $s,t>0$ with $|t-s|<1$ the lower one reads $\Phi(w,\b)>w$.
The function has a symmetric $J$-fraction
\begin{equation}\label{eq:cf0}
 \Phi(w,\b)=w+\cfrac{c_1(\b)}{w+\cfrac{c_2(\b)}{w+\cfrac{c_3(\b)}{w+\cdots}}}
 =w+\K_{k=1}^{\infty}\frac{c_k(\b)}{w}.
\end{equation}
In the companion paper \cite{P31} it is shown that, for every $\b>0$, this is a Stieltjes
fraction: $\Phi(w,\b)-w=\int w\,r_\b(\s)\,\dd\s/(w^2+\s^2)$ with an explicit, even and
strictly positive density $r_\b(\s)=\pi^{-1}\re\Phi(i\s,\b)$, so all $c_k(\b)>0$ and the
convergents give two-sided bounds for $F$.  The present paper studies the orthogonal
polynomials of $r_\b$ and the coefficients $c_k(\b)$ as functions of $k$ and of $\b$.

The case $t=1$, $s=\frac12$, i.e.\ $\b=\tfrac3{16}$, is Brouncker's continued fraction
for $4/\pi$ in functional form: by Bauer's formula \cite{Bauer},
$\Phi(w,\tfrac3{16})=\tfrac14\mathcal B(4w)$, where
$\mathcal B(z)=z+\K_{k\ge1}(2k-1)^2/(2z)$ is the Brouncker function, and
$c_k(\tfrac3{16})=(2k-1)^2/64$ for $k\ge2$.  A modern treatment with complete proofs is
Khrushchev's book \cite{Khrushchev}.  Continued fractions for gamma quotients are a central
theme of Chapter~12 of Ramanujan's second notebook \cite{BerndtII}.  Masson related them to
Meixner--Pollaczek \cite{Mas89} and Wilson \cite{Mas91} polynomials, and Cao, Tanigawa and
Zhai \cite{CTZ15,CTZ21} found multi-parameter extensions by repeated Bauer--Muir
transformations.  For general $\b$ the coefficients $c_k(\b)$ are rational functions of
$\b$ without a known closed form in $k$, while the logarithmic derivative of $\Phi$ has
Ramanujan's fraction with explicit coefficients \cite[Ch.~12, Entry~30]{BerndtII}.

The main results are the following.

{\bf(1)} \emph{The measure of $1/\Phi$} (Theorem~\ref{thm:recip}).  For every $\b>0$,
$1/\Phi$ is the Stieltjes transform of the probability density
$\tau_\b=\pi^{-1}\re(1/\Phi(i\s,\b))=r_\b/|\Phi(i\s,\b)|^2$.  It is even and strictly
decreasing on $[0,\infty)$, and all $c_k(\b)$, including $c_1$, are the squared
recurrence coefficients of its orthogonal polynomials.  A numerically stable form is given.
At the Brouncker point $\tau_{3/16}$ is Khrushchev's measure \cite[Thm~6.53]{Khrushchev}.

{\bf(2)} \emph{Brouncker growth} (Theorem~\ref{thm:carrier}).  For every $\b>0$,
$c_k(\b)\sim k^2/16$.  The proof applies the Lubinsky--Mhaskar--Saff theorem
\cite[Thm~2.3]{LMS}, which is quoted exactly and whose hypotheses are verified for $r_\b$.
The constant is independent of $\b$ because it depends only on the exponential rate $2\pi$
of the density.

{\bf(3)} \emph{The ladder and the exact cases} (Section~\ref{sec:ladder}).  For
$|t-s|=1/m$, $m\ge2$ an integer, the density is an elementary trigonometric factor times
$|\Gam(\b_1+i\s)|^{2m}$.  This factor reduces to a single term (a constant at $m=2$, one
harmonic $\cosh\pi\s$ at $m=3$) exactly for $m=2,3$.  At $m=2$
the measure is continuous Hahn and gives Brouncker's coefficients
(Proposition~\ref{prop:brou}); this is known, through the measure of $1/\Phi$
\cite[Thm~6.53, Cor.~6.54]{Khrushchev} and through Masson's treatment of Entry~25
\cite{Mas89}.  At $m=3$, i.e.\ $\b=\tfrac29$,
\[
 r_{2/9}(\s)=\tfrac{3\sqrt3}{8\pi^4}|\Gam(\tfrac23+i\s)|^6\cosh\pi\s ,
\]
and its images under $t=\s^2$ are Wilson weights.  The Wilson recurrence and a bisection
give the cube law \eqref{eq:c29} (Theorem~\ref{thm:c29}).  This recurrence was conjectured
and proved by Cao, Tanigawa and Zhai \cite[Open Problem~2$'$]{CTZ15}, \cite[Cor.~1.7]{CTZ21};
the proof here is a new, orthogonal-polynomial proof of the uncontracted recurrence, as
asked in \cite[Remark~9.5]{CTZ21}.  Its even contraction is Ramanujan's Entry~35 with all
three parameters equal to $\frac13$ (Remark~\ref{rem:entry35}).

{\bf(4)} \emph{Singularities and non-classicality} (Section~\ref{sec:classical}).
Lemma~\ref{lem:A} describes the analytic continuation of $r_\b$: its slits and branch
points, the zero-free strip $|\im\s|<\frac12$, and the tail of $(\log r_\b)'$ on a
sector.  Consequently, for $\b>0$ the measure is of Meixner--Pollaczek or continuous Hahn
type in $\s$ only at the Brouncker point (Theorem~\ref{thm:notclassical}).  Beyond $m=3$ the
ladder measures are not single Wilson measures in $\s^2$, and for $m\ge5$ and off the
ladder not even finite sums of polynomial multiples of such measures
(Proposition~\ref{prop:nowilson}).

{\bf(5)} \emph{The limit $\b\to\infty$} (Section~\ref{sec:hankel}).  For fixed
$u=\sqrt\b/w$ the ratio $\Phi/w$ tends to the elementary function
$G(u)=\sqrt{1+u^2}\exp(\arctan u/u-1)$, which is also the generating function of the
leading $\b$-coefficients of the moments (Theorem~\ref{thm:gf}).  The corresponding limit
law on $[-\frac12,\frac12]$ has the density
$u_+^{u_+}u_-^{u_-}\cos\pi y/(e\pi)$, $u_\pm=\frac12\pm y$, and the rescaled coefficients
$c_k(\b)/(4\b)$ converge to the coefficients of its $J$-fraction, which tend to $\frac1{16}$
(Theorem~\ref{thm:limitlaw}).  The Hankel determinants of the moments factor into
products of the $c_k$, which are explicit at $\b=-\tfrac34,\tfrac3{16},\tfrac29$.

Results (1), (2), (4) for general $\b$ and (5) are new.  Proposition~\ref{prop:brou} and
Theorem~\ref{thm:c29} are new proofs of known results, included because they are the two
points where the general measure reduces to a single classical weight.

The paper is organised as follows.  Section~\ref{sec:prelim} recalls the notation and the
results of \cite{P31} that are used.  Section~\ref{sec:recip} treats the measure of
$1/\Phi$ and the size of the moments, Section~\ref{sec:carrier} Brouncker growth,
Section~\ref{sec:ladder} the ladder and the exact cases, Section~\ref{sec:classical} the
singularities of $r_\b$ and non-classicality, and Section~\ref{sec:hankel} the limit
$\b\to\infty$.

\section{Preliminaries}\label{sec:prelim}
This section fixes the notation and collects, without proofs, the results of \cite{P31}
on which the paper rests.  All later references to \cite{P31} go through this section.

\subsection{Notation}
Since $F$ is symmetric in $t,s$, we may assume $d:=t-s\ge0$ for real $t,s$.  Put
\begin{equation}\label{eq:ab}
\begin{aligned}
 \b&=\tfrac14\bigl[1-(t-s)^2\bigr]=\b_1\b_2,\\
 \b_1&=\tfrac{1+t-s}2,\qquad \b_2=\tfrac{1-t+s}2,\\
 w&=x+\tfrac12(t+s-1).
\end{aligned}
\end{equation}
so that $\b_1+\b_2=1$, $d=\b_1-\b_2=\sqrt{1-4\b}$, $x+t=w+\b_1$, $x+s=w+\b_2$, and
\begin{equation}\label{eq:Phi-def}
 F(x,t,s)=\Phi(w,\b):=\left[\frac{\Gam(w+\b_1)}{\Gam(w+\b_2)}\right]^{1/d}.
\end{equation}
For $0<\b<\tfrac14$ we have $0<d<1$, and we write $m:=1/d>1$.  The confluent point
$\b=\tfrac14$ ($d=0$, $m=\infty$) is read by continuity, $\Phi(w,\tfrac14)=e^{\psi(w+1/2)}$,
with $\psi=\Gam'/\Gam$.  For $\b>\frac14$ put
\begin{equation}\label{eq:delta}
 \delta:=\sqrt{\b-\tfrac14}>0,\qquad \b_{1,2}=\tfrac12\pm i\delta,\qquad d=2i\delta ;
\end{equation}
these are the complex conjugate pairs $t,s$, and with the branch of $\log\Gam$ that is real
on $(0,\infty)$,
\begin{equation}\label{eq:Phi-complex}
 \Phi(w,\b)=\exp\Bigl\{\frac1\delta\arg\Gam\bigl(w+\tfrac12+i\delta\bigr)\Bigr\}>0
 \qquad(w>-\tfrac12),
\end{equation}
where $\arg\Gam=\im\log\Gam$ is the continuous argument.  The analytic continuation of
$\Phi(\cdot,\b)$ is the one of \cite[\S4.1]{P31}: for $0<\b<\frac14$ the logarithms of
$\Gam(z+\b_{1,2})$ are taken real on $(0,\infty)$ on the cut plane
$\mathbb C\setminus(-\infty,-\b_2]$; at $\b=\frac14$, $\Phi=e^{\psi(z+1/2)}$ on
$\mathbb C\setminus(-\infty,-\frac12]$; for $\b>\frac14$ the expression
$\exp\{(\log\Gam(z+\b_1)-\log\Gam(z+\b_2))/d\}$ of \eqref{eq:Phi-def} is used on the plane
slit along the two horizontal rays $(-\infty,-\frac12\mp i\delta]$.  In every case
$\Phi(\cdot,\b)$ is analytic and zero-free on a neighbourhood of the closed right
half-plane, and $\overline{\Phi(\bar z,\b)}=\Phi(z,\b)$.  We write $\Phi(z)$ for
$\Phi(z,\b)$ when $\b$ is fixed.

The ladder points are $d=1/m$ with an integer $m\ge2$, i.e.
\begin{equation}\label{eq:ladderbeta}
\b^{(m)}=\frac{m^2-1}{4m^2}\colon\qquad
\b^{(2)}=\tfrac3{16},\ \b^{(3)}=\tfrac29,\ \b^{(4)}=\tfrac{15}{64},\ \b^{(5)}=\tfrac6{25},\dots
\ \longrightarrow\ \tfrac14 .
\end{equation}

Table~\ref{tab:notation} lists the symbols that are shared with \cite{P31}.  The letter
$\kappa_n$ denotes orthonormal recurrence coefficients, so that $\kappa_n^2$ is the monic
one; the letter $A$ with an even index denotes the expansion coefficients $A_{2n}$.

\begin{table}[ht]
\centering
\caption{Notation shared with \cite{P31}.}\label{tab:notation}
\small
\begin{tabular}{@{}ll@{}}
\toprule
symbol & meaning\\
\midrule
$\b,\ \b_{1,2},\ d,\ \delta,\ m$ & parameters, \eqref{eq:ab}, \eqref{eq:delta}; $m=1/d$\\
$w$, $\Phi(w,\b)$ & intrinsic variable and Wallis power function, \eqref{eq:Phi-def}\\
$e_{2k}(\b)$, $A_{2n}(\b)$ & coefficients of the expansions \eqref{eq:logPhi-expansion}, \eqref{eq:odd}\\
$c_k(\b)$ & $J$-fraction coefficients \eqref{eq:cf}\\
$\mu_{2n}$ & moments $(-1)^nA_{2n+2}(\b)$ of $\rho_\b$\\
$r_\b$, $\rho_\b$, $C_\b$ & spectral density, measure $r_\b\,\dd\s$, edge constant \eqref{eq:edge}\\
$\chi_\b$, $\eta_\b$ & deficit angle \eqref{eq:deficit}, $\eta_\b(v)=\chi_\b(\sqrt v)/\pi$\\
$\tau_\b$ & density of $1/\Phi$ (Theorem~\ref{thm:recip})\\
$\kappa_n$, $\lambda_n$ & orthonormal and monic recurrence coefficients, $\lambda_n=\kappa_n^2$\\
\bottomrule
\end{tabular}
\end{table}

\subsection{Expansions and the formal continued fraction}
With the Bernoulli polynomials $B_n(u)$, the ordinary-Bernoulli expansion of \cite{BE034}
reads, in the intrinsic variables (see \cite[eqs.~(10)--(13)]{P31}),
\begin{equation}\label{eq:logPhi-expansion}
 \log\Phi(w,\b)\sim\log w+\sum_{k\ge1}\frac{e_{2k}(\b)}{w^{2k}},\qquad
 e_{2k}(\b)=-\frac{B_{2k+1}(\b_1)-B_{2k+1}(\b_2)}{d\,(2k)(2k+1)} ,
\end{equation}
where the divided difference is a polynomial in $\b$.  Exponentiation gives
\begin{equation}\label{eq:odd}
\begin{gathered}
\Phi(w,\b)\sim w+\frac{A_2(\b)}{w}+\frac{A_4(\b)}{w^3}+\frac{A_6(\b)}{w^5}+\cdots,\\
 A_{2n}=\frac1n\sum_{k=1}^{n}k\,e_{2k}A_{2n-2k}\ \ (A_0=1),
\end{gathered}
\end{equation}
where
\[
\begin{aligned}
 A_2&=\frac\b6,\\
 A_4&=-\frac{\b(13\b+6)}{360},\\
 A_6&=\frac{\b(737\b^2+954\b+360)}{45360}.
\end{aligned}
\]
Both expansions hold uniformly as
$|w|\to\infty$ in every closed sector $|\arg w|\le\pi-\varepsilon$, also for complex
conjugate parameters, by the uniform expansion of $\log\Gam(w+h)$ \cite[5.11.8]{DLMF}; in
particular they hold uniformly in the closed right half-plane, and
\begin{equation}\label{eq:Phi-large}
 \Phi(z)=z+O(1/|z|)\qquad(|z|\to\infty,\ |\arg z|\le\pi/2).
\end{equation}

The symmetric $J$-fraction \eqref{eq:cf0},
\begin{equation}\label{eq:cf}
\Phi(w,\b)=w+\K_{k=1}^{\infty}\frac{c_k(\b)}{w},
\end{equation}
is the fraction that corresponds to \eqref{eq:odd} (it exists, since all $D_n>0$ by
Theorem~A below).  With the formal moments
$\mu_{2n}:=(-1)^nA_{2n+2}(\b)$, $\mu_{2n+1}:=0$, the Hankel determinants
$D_0=1$, $D_n=\det(\mu_{i+j})_{i,j=0}^{n-1}$ and the monic recurrence
$p_{n+1}(\s)=\s p_n(\s)-\lambda_np_{n-1}(\s)$, $\lambda_n=D_{n+1}D_{n-1}/D_n^2$, one has
\cite[Ch.~I--III]{Chihara}
\begin{equation}\label{eq:c-hankel}
 c_1=\mu_0,\qquad c_{n+1}=\lambda_n\quad(n\ge1),
\end{equation}
since with $w=-iz$ one has $\int w\,\dd\rho(\s)/(w^2+\s^2)=i\int\dd\rho(\s)/(z-\s)$ for even
$\rho$, and an equivalence transformation turns $\mu_0/(z-\lambda_1/(z-\cdots))$ into
$\mu_0/(w+\lambda_1/(w+\cdots))$.  By \cite[eq.~(18)]{P31}
\begin{equation}\label{eq:ck}
\begin{aligned}
c_1&=\frac\b6,\\
c_2&=\frac{13\b+6}{60},\\
c_3&=\frac{3821\b^2+6264\b+2844}{1260(13\b+6)}.
\end{aligned}
\end{equation}
\[
c_4=\frac{3005293\b^4+12763458\b^3+22079556\b^2+14789304\b+3123360}
        {252(13\b+6)(3821\b^2+6264\b+2844)}.
\]

\subsection{The spectral density}
The central result of \cite{P31}, the explicit spectral density, is the following.

\begin{thmA}[{\cite[Theorem~1 and Lemma~4]{P31}}]
Let $\b>0$ and $r_\b(\s):=\pi^{-1}\re\Phi(i\s,\b)$, $\s\in\mathbb R$.  Then $r_\b$ is
even, real-analytic and strictly positive.  For $\s\ge0$ the continuous argument of
$\Phi(i\s,\b)$ equals $\frac\pi2-\chi_\b(\s)$, and
\begin{equation}\label{eq:deficit}
\begin{gathered}
 r_\b(\s)=\frac1\pi\,\bigl|\Phi(i\s,\b)\bigr|\,\sin\chi_\b(\s),\\
 \chi_\b(\s)=
 \begin{cases}
  \dfrac1d\arctan\dfrac{\sin\pi d}{e^{2\pi|\s|}+\cos\pi d}, & 0<\b<\tfrac14,\\[2.2ex]
  \dfrac{\pi}{e^{2\pi|\s|}+1}, & \b=\tfrac14,\\[2.2ex]
  \dfrac1{2\delta}\operatorname{artanh}\dfrac{\sinh2\pi\delta}{e^{2\pi|\s|}+\cosh2\pi\delta}, & \b>\tfrac14,
 \end{cases}
 \end{gathered}
\end{equation}
where $\chi_\b$ decreases on $[0,\infty)$ from $\chi_\b(0)=\frac\pi2$ to $0$.  As
$|\s|\to\infty$,
\begin{equation}\label{eq:edge}
 r_\b(\s)=C_\b\,|\s|\,e^{-2\pi|\s|}\Bigl(1-\frac{\b}{6\s^2}+O(\s^{-4})\Bigr),\qquad
 C_\b=\frac{\sin\pi d}{\pi d}
\end{equation}
\textup(so $C_{1/4}=1$ and $C_\b=\sinh(2\pi\delta)/(2\pi\delta)$ for $\b>\tfrac14$\textup).
For $\re w>0$,
\begin{equation}\label{eq:repdens}
\Phi(w,\b)-w=\int_{\mathbb R}\frac{w\,r_\b(\s)}{w^2+\s^2}\,\dd\s ,
\end{equation}
the measure $\rho_\b=r_\b\,\dd\s$ has total mass $c_1=\frac\b6$ and moments
$\int\s^{2n}\dd\rho_\b=\mu_{2n}=(-1)^nA_{2n+2}(\b)$, the moment problem is determinate,
all $c_k(\b)>0$, and the convergents of \eqref{eq:cf} converge to $\Phi(w,\b)$ for
$\re w>0$.
\end{thmA}

Two further facts from the proof are used.  For $0<\b<\frac14$ the reflection formula
gives \cite[eqs.~(27), (28)]{P31}
\begin{equation}\label{eq:ratiorefl}
\frac{\Gam(\b_1+i\s)}{\Gam(\b_2+i\s)}
=\frac{|\Gam(\b_1+i\s)|^2}{\pi}\,\sin\bigl(\pi(\b_1-i\s)\bigr),
\end{equation}
and consequently
\begin{multline}\label{eq:rclosed}
r_\b(\s)=\frac1\pi
\Bigl[\frac{|\Gam(\b_1+i\s)|^{2}}{\pi}\Bigr]^{1/d}
\Bigl[\frac{\cosh(2\pi\s)+\cos\pi d}{2}\Bigr]^{1/(2d)}
\\
\times\cos\Bigl(\frac1d\arctan\Bigl(\tan\frac{\pi d}2\tanh\pi\s\Bigr)\Bigr).
\end{multline}
The representation \eqref{eq:repdens} is proved in \cite[Proposition~5]{P31} by a contour
argument: Cauchy's theorem for $\Phi(z)\,2w/(z^2-w^2)$ on the right half-disc of radius
$R$, positively oriented: the residue at $z=w$ is $\Phi(w)$, and in the limit the vertical
side gives $2\pi i\,w\int r_\b(\s)\,\dd\s/(w^2+\s^2)$ and the semicircle $2\pi i\,w$ by
\eqref{eq:Phi-large}.  Conversely, if a function $f$, analytic
in $\re w>0$ and continuous up to the imaginary axis, has such a representation with a
continuous even density $r$, then letting $\varepsilon\downarrow0$ in
$\re f(\varepsilon+iy)$ (a sum of two Poisson kernels against $r$) gives
$r(y)=\pi^{-1}\re f(iy)$ (boundary inversion, the Stieltjes--Perron formula
\cite[p.~124]{Akhiezer}; see \cite[\S4.1]{P31}).  Finally, \cite{P31} gives the following
exponential representation.

\begin{propB}[{\cite[Proposition~9]{P31}}]
Let $\b>0$ and $\eta_\b(v):=\pi^{-1}\chi_\b(\sqrt v)$, $v\ge0$.  Then $0<\eta_\b\le\frac12$,
$\eta_\b(v)=O(e^{-2\pi\sqrt v})$, and for $\re w>0$
\begin{equation}\label{eq:exprep}
 \log\frac{\Phi(w,\b)}{w}=\int_0^\infty\frac{\eta_\b(v)\,\dd v}{w^2+v},
 \qquad \int_0^\infty\eta_\b(v)\,\dd v=\frac\b6 .
\end{equation}
\end{propB}

\section{The measure of \texorpdfstring{$1/\Phi$}{1/Phi}}\label{sec:recip}
The contour argument that represents $\Phi-w$ also represents $1/\Phi$.  This gives a
second probability density attached to the same coefficients, and it is the natural
measure for the convergents of $1/\Phi$.

\begin{theorem}[The measure of $1/\Phi$]\label{thm:recip}
Let $\b>0$ and
\[
 \tau_\b(\s):=\frac1\pi\re\frac1{\Phi(i\s,\b)}
 =\frac{r_\b(\s)}{|\Phi(i\s,\b)|^2}\qquad(\s\in\mathbb R).
\]
Then $\tau_\b$ is an even, real-analytic, strictly positive probability density,
strictly decreasing on $[0,\infty)$.  As $|\s|\to\infty$,
\begin{equation}\label{eq:tautail}
\tau_\b(\s)=C_\b|\s|^{-1}e^{-2\pi|\s|}\Bigl(1+\frac{\b}{6\s^2}+O(\s^{-4})\Bigr),
\end{equation}
and for $\re w>0$
\begin{equation}\label{eq:recip}
 \frac1{\Phi(w,\b)}=\int_{\mathbb R}\frac{w\,\tau_\b(\s)}{w^2+\s^2}\,\dd\s
 =\cfrac{1}{w+\cfrac{c_1(\b)}{w+\cfrac{c_2(\b)}{w+\ddots}}} .
\end{equation}
Hence, for every $k\ge1$, $c_k(\b)$ is the $k$-th monic recurrence coefficient of the
orthogonal polynomials of $\tau_\b$,
\[
p_{-1}=0,\qquad p_0=1,\qquad p_1(\s)=\s,\qquad
p_{k+1}(\s)=\s p_k(\s)-c_k(\b)p_{k-1}(\s),
\]
and $\rho_\b/c_1$ is the first associated measure of $\tau_\b\,\dd\s$.
\end{theorem}

\begin{proof}
First, $\Phi$ has no zeros on the closed right half-plane.  For $\re w>0$ both terms of
$w/(w^2+\s^2)=\frac12[(w-i\s)^{-1}+(w+i\s)^{-1}]$ have positive real part, so
\eqref{eq:repdens} gives $\re\Phi(w)>\re w>0$, and on the imaginary axis
$\re\Phi(i\s)=\pi r_\b(\s)>0$.  Hence $1/\Phi$ is analytic on a neighbourhood of the
closed right half-plane, and by \eqref{eq:Phi-large}, $1/\Phi(z)=1/z+O(|z|^{-3})$ there.

By \eqref{eq:edge} and \eqref{eq:Phi-large},
$\tau_\b(\s)=O(|\s|^{-1}e^{-2\pi|\s|})$ as $|\s|\to\infty$.  Thus the integral in
\eqref{eq:recip} converges absolutely and locally uniformly for $\re w>0$ and defines an
analytic function there.

The integral in \eqref{eq:recip} is obtained by the contour argument recalled in
\S\ref{sec:prelim}, now applied to
\[
 H(z)=\frac1{\Phi(z)}\,\frac{2w}{z^2-w^2},\qquad w>0 .
\]
By the residue theorem on the right half-disc $\{|z|<R,\ \re z>0\}$, positively oriented,
$2\pi i/\Phi(w)=\oint H(z)\,\dd z$.  On the vertical side, $z=i\s$ with $\s$ from $R$ to
$-R$, the imaginary part of $1/\Phi(i\s)$ is odd and cancels, while its real part is
$\pi\tau_\b(\s)$, so this side contributes $2\pi i\,w\int_{-R}^{R}\tau_\b(\s)\,\dd\s/(w^2+\s^2)$.
On the semicircle $H(z)=O(R^{-3})$, so its contribution is $O(R^{-2})$.  Letting
$R\to\infty$ proves the integral representation for $w>0$, and both sides are analytic in
$\re w>0$.

The density $\tau_\b=r_\b/|\Phi(i\s)|^2$ is even, real-analytic and positive, because
$r_\b$ is and $\Phi(-i\s)=\overline{\Phi(i\s)}\ne0$.  By monotone convergence its total
mass is
\[
 \int_{\mathbb R}\tau_\b
 =\lim_{w\to\infty}\int_{\mathbb R}\frac{w^2\,\tau_\b(\s)}{w^2+\s^2}\,\dd\s
 =\lim_{w\to\infty}\frac{w}{\Phi(w)}=1.
\]
The uniform expansion \eqref{eq:odd}, together with
$\re\Phi(i\s)=\pi r_\b(\s)=O(|\s|e^{-2\pi|\s|})$, gives
$|\Phi(i\s)|^2=\s^2\bigl(1-\frac{\b}{6\s^2}+O(\s^{-4})\bigr)^2$, and \eqref{eq:edge} gives
\eqref{eq:tautail}.  The continued fraction in \eqref{eq:recip} follows from
$1/\Phi=1/(w+(\Phi-w))$ and \eqref{eq:cf}.  Since $\tau_\b$ has all moments
$\mu_{2n}(\tau_\b)=\int\s^{2n}\tau_\b$ by \eqref{eq:tautail}, the integral in
\eqref{eq:recip} has the asymptotic expansion $\sum_{n\ge0}(-1)^n\mu_{2n}(\tau_\b)w^{-2n-1}$
as $w\to+\infty$.  By \eqref{eq:odd} this is the formal reciprocal of
$w+\sum_{n\ge1}A_{2n}w^{1-2n}$, whose corresponding $J$-fraction is
$1/(w+\K_{k\ge1}c_k/w)$.  Hence the correspondence behind \eqref{eq:c-hankel}, applied to
the probability measure $\tau_\b(\s)\,\dd\s$, gives the recurrence coefficients
$\lambda_k=c_k$, $k\ge1$.  For the
associated measure, the same correspondence is applied to
\[
 \frac{\Phi-w}{c_1}=\cfrac{1}{w+\cfrac{c_2}{w+\ddots}},
\]
which is the transform of $\rho_\b/c_1$ \cite[Ch.~III]{Chihara}; this measure is unique,
since the moment problem of $\rho_\b$ is determinate by Theorem~A.

It remains to prove the monotonicity.  By \eqref{eq:deficit},
$\pi\tau_\b(\s)=\sin\chi_\b(\s)/|\Phi(i\s)|$.  Each of the three explicit formulas in
\eqref{eq:deficit} gives $\chi_\b'(\s)<0$ for $\s>0$.  Thus it suffices to show that
$|\Phi(i\s)|$ increases strictly there.  For $0<d<1$,
\[
 \frac{\dd}{\dd\s}\log|\Phi(i\s)|
 =-\frac1d\im\bigl[\psi(\b_1+i\s)-\psi(\b_2+i\s)\bigr]>0,
\]
because $\im\psi(a+i\s)=\sum_{k\ge0}\s/((k+a)^2+\s^2)$ decreases in $a>0$ and
$\b_1>\b_2$.  In the other two ranges the same derivative is
\[
\begin{cases}
 \dfrac{\dd}{\dd\s}\re\psi(\tfrac12+i\s), & \b=\tfrac14,\\[2ex]
 \dfrac1{2\delta}\Bigl[\re\psi\bigl(\tfrac12+i(\s+\delta)\bigr)
 -\re\psi\bigl(\tfrac12+i(\s-\delta)\bigr)\Bigr], & \b>\tfrac14.
\end{cases}
\]
Both are positive, since
$\re\psi(\tfrac12+iu)=\psi(\tfrac12)+\sum_{k\ge0}u^2/\bigl((k+\tfrac12)((k+\tfrac12)^2+u^2)\bigr)$
increases strictly in $|u|$, and for $\s>0$, $|\s+\delta|>|\s-\delta|$.  Since
$0<\chi_\b\le\frac\pi2$ and $\chi_\b$ decreases strictly, $\sin\chi_\b(\s)$ is positive and
strictly decreasing; so is $1/|\Phi(i\s)|$, hence $\tau_\b(\s)$.
\end{proof}

\begin{remark}[Numerical evaluation]
For large $\s$ the quantity $\re(1/\Phi(i\s))$ is exponentially small compared with
$|1/\Phi(i\s)|\approx1/\s$, so its direct evaluation cancels badly; in double precision it
is meaningless from about $\s=6$ when $C_\b\approx1$.  The stable form is
\begin{equation}\label{eq:taustable}
 \tau_\b(\s)=\frac{\sin\chi_\b(\s)}{\pi\,|\Phi(i\s,\b)|},
\end{equation}
with $\chi_\b$ from \eqref{eq:deficit}, which involves no cancellation.  The modulus is
computed from real parts of log-gamma functions:
\[
\log|\Phi(i\s)|=
\begin{cases}
 \dfrac1d\re\bigl[\log\Gam(\b_1+i\s)-\log\Gam(\b_2+i\s)\bigr],
   &0<\b<\tfrac14,\\[2ex]
 \re\psi(\tfrac12+i\s),&\b=\tfrac14,\\[2ex]
 \dfrac1{2\delta}\bigl[\arg\Gam(\tfrac12+i(\s+\delta))
 -\arg\Gam(\tfrac12+i(\s-\delta))\bigr],&\b>\tfrac14.
\end{cases}
\]
Here $\arg\Gam$ is the continuous, unwrapped argument on the branch fixed in
\S\ref{sec:prelim}, not the principal argument.  The same applies to
$r_\b=\pi^{-1}|\Phi(i\s)|\sin\chi_\b$.
\end{remark}

At the Brouncker point $\Phi(w,\frac3{16})=[\Gam(w+\frac34)/\Gam(w+\frac14)]^2$, and
Proposition~\ref{prop:brou} below together with
$|\Phi(i\s,\tfrac3{16})|^2=|\Gam(\tfrac34+i\s)/\Gam(\tfrac14+i\s)|^4$ gives
\[
 \tau_{3/16}(\s)=\frac{|\Gam(\tfrac14+i\s)|^4}{2\pi^3},
\]
which is Khrushchev's measure \cite[Thm~6.53]{Khrushchev}.

\begin{remark}[Large-order behaviour of the expansion]
Insert \eqref{eq:edge} into
\[
 \mu_{2n}=2\int_0^\infty\s^{2n}r_\b(\s)\,\dd\s.
\]
For a fixed sufficiently large $R$, the contribution of $[0,R]$ is $O(R^{2n})$, hence
negligible relative to the factorial main term.  On $[R,\infty)$ the $O(\s^{-4})$
remainder in \eqref{eq:edge} contributes
\[
 O\left(\frac{\Gamma(2n-2)}{(2\pi)^{2n-2}}\right),
\]
which is a relative $O(n^{-4})$.  Therefore
\[
 (-1)^nA_{2n+2}(\b)=\frac{2C_\b\,(2n+1)!}{(2\pi)^{2n+2}}
 \Bigl(1-\frac{\b}{6}\,\frac{4\pi^2}{2n(2n+1)}+O(n^{-4})\Bigr)\qquad(n\to\infty).
\]
In particular,
\[
 (-1)^nA_{2n+2}(\b)\sim\frac{2C_\b(2n+1)!}{(2\pi)^{2n+2}}.
\]
Thus the coefficients of \eqref{eq:odd} alternate in sign and have factorial growth.  The
expansion diverges for every fixed $w$, while \eqref{eq:cf} gives its convergent
resummation for $\re w>0$.
\end{remark}

\section{Brouncker growth}\label{sec:carrier}
This section proves that $c_k(\b)\sim k^2/16$ for every $\b>0$.  By
Theorem~A the spectral density has a common exponential factor,
\begin{equation}\label{eq:hfactor}
 r_\b(\s)=u_\b(\s)\,e^{-2\pi|\s|},\qquad
 \frac{u_\b(\s)}{|\s|}\ \longrightarrow\ C_\b\quad(|\s|\to\infty),
\end{equation}
with $u_\b$ even, positive and continuous.  The exponential factor is common to the
family, while the leading tail constant $C_\b$ may depend on $\b$.  This common
exponential rate gives the universal law
\begin{equation}\label{eq:carrier-asymptotic}
 c_k(\b)\sim\frac{k^2}{16}\qquad(k\to\infty),
\end{equation}
which we call \emph{Brouncker growth}.  Here $k$ is the index in \eqref{eq:cf}; estimates
of size $n^2/4$ in a bisected index $k=2n$ or $k=2n+1$ express the same law.

\subsection*{The theorem of Lubinsky, Mhaskar and Saff}
We quote the definitions and the theorem from \cite[pp.~66--68]{LMS}.  Inside the
quotation the symbols are those of \cite{LMS}; in particular $w$ and $A_n$ there are not
our $w$ and $A_{2n}$, and the exponent $\rho$ below is not our measure $\rho_\b$.  For a weight $w$ on $\mathbb R$ with orthonormal
polynomials $p_n(w,x)=\gamma_nx^n+\cdots$, $\gamma_n>0$, the recurrence is
\cite[p.~66]{LMS}
\[
 xp_n(w,x)=A_{n+1}p_{n+1}(w,x)+B_np_n(w,x)+A_np_{n-1}(w,x),\qquad
 A_n=\gamma_{n-1}/\gamma_n .
\]

\begin{quote}\small
\textbf{Definition 2.1} \cite[p.~67]{LMS}.  Let $W(x):=\exp(-Q(x))$, where $Q(x)$ is
even, continuous and $Q'(x)$ exists for $x>0$, while $xQ'(x)$ remains bounded as
$x\to0+$.  Further, assume that $Q'''(x)$ exists for $x$ large enough and for some $C>0$
and $\a>0$,
\begin{align*}
&\text{(2.1)}\quad Q'(x)>0,\quad x\text{ large enough},\\
&\text{(2.2)}\quad x^2|Q'''(x)|/Q'(x)\le C,\quad x\text{ large enough},
\end{align*}
and
\[
\text{(2.3)}\quad \lim_{x\to\infty}\bigl(1+xQ''(x)/Q'(x)\bigr)=\a .
\]
Then we shall call $W$ a \emph{very smooth Freud weight} of order $\a$ and write
$W\in\mathrm{VSF}(\a)$.

\smallskip
Associated with each $W\in\mathrm{VSF}(\a)$, we define $a_n:=a_n(W)$ to be the positive
root of the equation
\[
\text{(2.4)}\quad n=(2/\pi)\int_0^1a_nxQ'(a_nx)(1-x^2)^{-1/2}\,\dd x .
\]

\smallskip
\textbf{Definition 2.2} \cite[p.~68]{LMS}.  Let
\[
\text{(2.7)}\quad w(x):=\prod_{j=1}^N|x-z_j|^{\Delta_j},\qquad x\in\mathbb R,
\]
where $N\ge1$; $z_1,z_2,\dots,z_N$ are distinct complex numbers,
$\Delta_1,\Delta_2,\dots,\Delta_N\in\mathbb R$, and, for each real $z_j$, the corresponding
$\Delta_j>-\frac12$.  Then we shall call $w$ a \emph{generalized Jacobi factor}.

\smallskip
\textbf{Theorem 2.3} \cite[p.~68]{LMS}.  \emph{Let $W\in\mathrm{VSF}(\a)$ for some $\a>0$,
and let $a_n=a_n(W)$ be the root of \textup{(2.4)} for $n$ large enough.  Further, let $w$
be a generalized Jacobi factor, and let $P(x)$ be a polynomial of degree less than $\a$.
Finally, let}
\[
\text{(2.8)}\quad \hat W(x):=\Psi(x)w(x)W(x)\exp(P(x)),\qquad x\in\mathbb R,
\]
\emph{where $\Psi(x)$ is nonnegative in $\mathbb R$, $\Psi(x)\in L_\infty(\mathbb R)$, and}
\[
\text{(2.9)}\quad \lim_{|x|\to\infty}\Psi(x)=1 .
\]
\emph{Then the recurrence coefficients $A_n(\hat W^2)$, $B_n(\hat W^2)$ satisfy}
\[
\text{(2.10)}\quad \lim_{n\to\infty}A_n(\hat W^2)/a_n=\tfrac12
\qquad\text{and}\qquad
\text{(2.11)}\quad \lim_{n\to\infty}B_n(\hat W^2)/a_n=0 .
\]
\end{quote}

For $\Psi\equiv1$, $P\equiv0$, $w(x)=|x|^{\rho/2}$ $(\rho>-1)$ and $W=e^{-|x|^\a}$ this is
Freud's conjecture (see also the survey \cite[pp.~216--217]{LubAAM}).  In our notation,
$\kappa_n:=A_n(\hat W^2)$ is the orthonormal recurrence coefficient of the weight
$\hat W^2$, and the monic recurrence coefficient is $\lambda_n=\kappa_n^2$.

\begin{theorem}[Brouncker growth]\label{thm:carrier}
For every $\b>0$ the $J$-fraction coefficients satisfy
\eqref{eq:carrier-asymptotic}.  In particular, the coefficient $\tfrac1{16}$ is
independent of $\b$.
\end{theorem}

\begin{proof}
We apply Theorem~2.3 of \cite{LMS} with the following data, and check each hypothesis.

(a) $W(x)=e^{-\pi|x|}$, i.e.\ $Q(x)=\pi|x|$.  $Q$ is even and continuous;
$Q'(x)=\pi$ exists for $x>0$, and $xQ'(x)=\pi x\to0$ as $x\to0+$; $Q''=Q'''=0$ exist on
$(0,\infty)$.  Then (2.1) holds since $Q'=\pi>0$, (2.2) holds with any $C>0$ since
$Q'''=0$, and $1+xQ''(x)/Q'(x)=1$, so (2.3) holds with order $1$.  Thus
$W\in\mathrm{VSF}(1)$.

(b) The generalised Jacobi factor is $v(x)=|x-i|^{1/2}$ (the $w$ of Definition~2.2): $N=1$,
$z_1=i$, $\Delta_1=\frac12\in\mathbb R$.  Since $z_1$ is not real, the condition
$\Delta_j>-\frac12$ does not apply (it holds anyway).  Moreover $v(x)^2=(1+x^2)^{1/2}$.

(c) $P(x)=\frac12\log C_\b$.  If $C_\b\ne1$, then $P$ has degree $0<1$; if $C_\b=1$,
it is the admissible zero polynomial.  Here $C_\b>0$ by \eqref{eq:edge}.

(d) Put
\[
 \Psi(x)=\Bigl[\frac{r_\b(x)}{C_\b\,(1+x^2)^{1/2}e^{-2\pi|x|}}\Bigr]^{1/2}.
\]
By Theorem~A, $r_\b$ is continuous and strictly positive, so $\Psi$ is continuous and
positive on $\mathbb R$.  By \eqref{eq:edge} and $(1+x^2)^{1/2}/|x|\to1$,
$\Psi(x)\to1$ as $|x|\to\infty$, which is (2.9); a continuous function with finite limits
at $\pm\infty$ is bounded, so $\Psi\in L_\infty(\mathbb R)$.

(e) With these data, (2.8) gives
$\hat W^2=\Psi^2v^2W^2e^{2P}=r_\b$.  All moments of $r_\b$ are finite by \eqref{eq:edge}, so
$\hat W^2$ is a weight function in the sense of \cite[p.~65]{LMS}.

(f) For $Q'(x)=\pi$ equation (2.4) reads
$n=\frac2\pi\int_0^1a_nx\,\pi\,(1-x^2)^{-1/2}\dd x=2a_n$, so $a_n=n/2$ for every $n$.

Theorem~2.3 now gives $\kappa_n/a_n\to\frac12$, i.e.\ $\kappa_n\sim n/4$.  Since $r_\b$
is even, its monic orthogonal polynomials satisfy
$p_{n+1}=\s p_n-\kappa_n^2p_{n-1}$, and $\kappa_n^2=\lambda_n=c_{n+1}$ by
\eqref{eq:c-hankel}.  Therefore $c_{n+1}\sim n^2/16$, equivalently $c_k\sim k^2/16$.  The
number $a_n$ depends only on the rate $\pi$ of $W$, i.e.\ on the rate $2\pi$ of $r_\b$, so
the constant is independent of $\b$.
\end{proof}

By Theorem~\ref{thm:recip}, the same law holds for the recurrence coefficients of
$\tau_\b$, which are again the $c_k$.  At the two exactly solved points of
Section~\ref{sec:ladder} the theorem agrees with the closed forms
\eqref{eq:brou-ck} and \eqref{eq:c29}.

\begin{remark}[Numerical second-order behaviour]
At the Brouncker point $4\sqrt{c_k}-k=-\frac12$ for every $k\ge2$, and at $\b=\frac29$ the
cube law \eqref{eq:c29} gives $4\sqrt{c_k}-k=-\frac12+O(1/k)$.  For other $\b$ the exact
rational values of $c_k(\b)$ give, at $k=119$ and $k=120$,
\begin{center}\small
\begin{tabular}{@{}lcc@{}}
\toprule
$\b$ & $4\sqrt{c_{119}}-119$ & $4\sqrt{c_{120}}-120$\\
\midrule
$\frac1{10}$ & $-0.50059$ & $-0.50111$\\
$\frac14$ & $-0.49936$ & $-0.49937$\\
$1$ & $-0.49084$ & $-0.49092$\\
\bottomrule
\end{tabular}
\end{center}
This second-order behaviour lies beyond Theorem~2.3 of \cite{LMS}, which gives only the
ratio $\kappa_n/a_n$; it is not used in this paper.
\end{remark}

\section{The ladder and the exact cases}\label{sec:ladder}
On the ladder \eqref{eq:ladderbeta} the function $\Phi$ is a single-valued power of a gamma
quotient, and the density becomes elementary up to a gamma factor.  This section
identifies the two ladder points at which the density is a single classical weight and
derives their recurrence coefficients from the measure.

\subsection{The ladder densities}
Let $d=1/m$, $m\ge2$ an integer.  Then $\b_1=\frac{m+1}{2m}$,
$\Phi=[\Gam(z+\b_1)/\Gam(z+\b_2)]^{m}$, and \eqref{eq:ratiorefl} gives
\begin{equation}\label{eq:ladderdens}
r_{\b^{(m)}}(\s)=\frac1\pi\Bigl[\frac{|\Gam(\b_1+i\s)|^{2}}{\pi}\Bigr]^{m}
\re\,\sin^{m}\bigl(\pi(\b_1-i\s)\bigr).
\end{equation}
The factor $\re\sin^m(\pi\b_1-i\pi\s)$ is explicit.  Expand
\[
 \sin^m z=(2i)^{-m}\sum_{k=0}^m\binom mk(-1)^ke^{i(m-2k)z}
\]
at $z=\pi\b_1-i\pi\s$, pair $k$ with $m-k$, and use
$(m-2k)\pi\b_1-\frac{m\pi}2+k\pi=\frac\pi2-\frac{k\pi}m$.  This gives
\begin{multline}\label{eq:harmonics}
 \re\sin^m\bigl(\pi\b_1-i\pi\s\bigr)\\
 =2^{1-m}\sum_{1\le k<m/2}\binom mk\sin\frac{k\pi}m\,\cosh\bigl((m-2k)\pi\s\bigr)
 +\varepsilon_m\,2^{-m}\binom m{m/2},
\end{multline}
with $\varepsilon_m=1$ for $m$ even and $\varepsilon_m=0$ for $m$ odd.  The top harmonic
$k=0$ is absent, as it must be, since it would destroy the decay rate $2\pi$ of
\eqref{eq:edge}; every remaining coefficient is positive, and there are $\lfloor m/2\rfloor$
terms: one for $m=2,3$ and at least two for $m\ge4$.

For $m=2$ only the constant term remains,
$\re\sin^2\bigl(\tfrac{3\pi}4-i\pi\s\bigr)=\frac12$.  For $m=3$ only the first
harmonic remains,
$\re\sin^3\bigl(\tfrac{2\pi}3-i\pi\s\bigr)=\frac34\sin\frac{2\pi}3\,\cosh\pi\s$, and hence
\begin{equation}\label{eq:r29}
r_{2/9}(\s)=\frac{3\sqrt3}{8\pi^4}\,\bigl|\Gam(\tfrac23+i\s)\bigr|^{6}\cosh\pi\s .
\end{equation}
For $m=4$, $\b_1=\frac58$,
\begin{equation}\label{eq:m4}
 \re\sin^4\bigl(\tfrac{5\pi}{8}-i\pi\s\bigr)=\frac18\bigl(3+2\sqrt2\cosh 2\pi\s\bigr).
\end{equation}

\subsection{The Brouncker point}
At $\b=\frac3{16}$, $\b_1=\frac34$ and
$\Phi(w,\tfrac3{16})=[\Gam(w+\tfrac34)/\Gam(w+\tfrac14)]^2$.  Three closely related
fractions share the tail of Brouncker's fraction.  Khrushchev
\cite[Thm~6.53]{Khrushchev} gives the measure of $1/\mathcal B$, i.e.\ of $1/\Phi$, which
is the continuous Hahn measure with $a=b=\tfrac14$.  Masson \cite[Thm~2]{Mas89}, for
Ramanujan's Entry~25, gives at $k=0$ the measure of the $J$-fraction with partial
numerators $(2n-1)^2/4$; his gamma quotient at $k=0$ is $\Phi(-iz/4,\tfrac3{16})$, so that
fraction is $1/(2i(\Phi+w))$ with $z=4iw$.  The measure of $\Phi-w$ itself is the first
associated measure of both, and it is again classical.

A continuous Hahn weight is, up to a positive constant \cite[\S9.4]{KLS},
\begin{equation}\label{eq:ch-weight}
 W_{a,b}(\s)=\Gam(a+i\s)\Gam(b+i\s)\Gam(\bar a-i\s)\Gam(\bar b-i\s),
 \qquad \re a,\re b>0,
\end{equation}
and a symmetric Meixner--Pollaczek weight is
\begin{equation}\label{eq:mp-weight}
 W_\lambda(\s)=|\Gam(\lambda+i\s)|^2,\qquad \lambda>0
\end{equation}
\cite[\S9.7]{KLS}, again up to a positive constant and, in the non-symmetric form, an
exponential tilt.

\begin{proposition}[cf.\ {\cite[Thm~6.53, Cor.~6.54]{Khrushchev}}, \cite{Mas89}]\label{prop:brou}
At the Brouncker point,
\begin{equation}\label{eq:brou}
 r_{3/16}(\s)=\frac{|\Gam(\tfrac34+i\s)|^4}{2\pi^3},
\end{equation}
which is the continuous Hahn weight \eqref{eq:ch-weight} with $a=b=\tfrac34$, and
\begin{equation}\label{eq:brou-ck}
 c_1=\tfrac1{32},\qquad c_k=\frac{(2k-1)^2}{64}\quad(k\ge2).
\end{equation}
In particular $\int_{\mathbb R}|\Gam(\tfrac34+i\s)|^4\,\dd\s=\pi^3/16$.
\end{proposition}
\begin{proof}
By \eqref{eq:ladderdens} with $m=2$ and $\re\sin^2(\frac{3\pi}4-i\pi\s)=\frac12$, we get
\eqref{eq:brou}.  The monic recurrence of the symmetric continuous Hahn family
\cite[\S9.4, (9.4.3)--(9.4.4)]{KLS},
\[
 \lambda_n=\frac{n(n+4a-2)(n+2a-1)^4}{(2n+4a-3)(2n+4a-2)^2(2n+4a-1)},
\]
for $a>0$ and $n\ge1$ (with removable exceptional cases read by continuity), reduces at
$a=\tfrac34$ to
$\lambda_n=n(n+1)(n+\tfrac12)^4/\bigl((2n)(2n+1)^2(2n+2)\bigr)=(2n+1)^2/64$.
Therefore $c_k=\lambda_{k-1}=(2k-1)^2/64$ for $k\ge2$ by \eqref{eq:c-hankel}, and
$c_1=\int\dd\rho_{3/16}=\b/6=\frac1{32}$.  This gives the integral, which is also Barnes'
first lemma \cite[5.13.3]{DLMF}: $\frac1{2\pi}\int|\Gam(\tfrac34+i\s)|^4\dd\s
=\Gam(\tfrac32)^4/\Gam(3)=\pi^2/32$.
\end{proof}

\begin{remark}[The residual at the Brouncker point]
For every fixed $k\ge2$, $c_k(\b)=D_kD_{k-2}/D_{k-1}^2$ is a rational function of $\b$
whose denominator is positive for $\b>0$ (Theorem~A), so it is regular at
$\b=\tfrac3{16}$, where $c_k=(2k-1)^2/64$.  Hence the residual is divisible by $16\b-3$:
\begin{equation}\label{eq:resid}
64\,c_k(\b)=(2k-1)^2+(16\b-3)\,R_k(\b)\qquad(k\ge2),
\end{equation}
with $R_k$ rational.  By \eqref{eq:ck},
\[
 32c_1-1=\frac{16\b-3}{3},\qquad
 R_2(\b)=\frac{13}{15},\qquad
 R_3(\b)=\frac{3821\b+582}{315(13\b+6)}.
\]
The identity \eqref{eq:resid} is purely algebraic.
\end{remark}

\subsection{Wilson reduction and the cube recurrence at
\texorpdfstring{$\b=\tfrac29$}{beta=2/9}}
In the variable $\s$ the weight \eqref{eq:r29} is not of Meixner--Pollaczek or continuous
Hahn type (Theorem~\ref{thm:notclassical}).  After the quadratic change $t=\s^2$, however,
it becomes a Wilson weight \cite{Wilson80}, \cite[\S9.1]{KLS}.  The recurrence
\eqref{eq:c29} below was conjectured by Cao, Tanigawa and Zhai
\cite[Open Problem~2$'$]{CTZ15} and proved by them through two Bauer--Muir
transformations \cite[Cor.~1.7]{CTZ21}.  Cohen's dictionary lists the fraction for
$1/\Phi(z/6,\tfrac29)=\bigl(\Gam(\frac{z+2}6)/\Gam(\frac{z+4}6)\bigr)^3$ as
\cite[6.8.27]{Cohen26}, and Cohen and Zudilin \cite{CZ25} use continued fractions to obtain
irrationality measures for $(\Gam(\tfrac13)/\Gam(\tfrac23))^3=1/\Phi(0,\tfrac29)$.  Here
the recurrence is derived from the density \eqref{eq:r29} by the Wilson recurrence and a
bisection.  The duplication formula is used in the same way in Khrushchev's remark that
Brouncker's polynomials are Wilson polynomials \cite[Preface]{Khrushchev}.

We use the Wilson weight
\[
 W(\s;a_1,a_2,a_3,a_4)=
 \left|\frac{\Gam(a_1+i\s)\Gam(a_2+i\s)\Gam(a_3+i\s)\Gam(a_4+i\s)}
 {\Gam(2i\s)}\right|^2 .
\]
If exactly one parameter is zero while the other three have positive real parts, the value
at $\s=0$ is understood by continuous extension; equivalently, the identities below may
first be read for $\s\ne0$.

\begin{lemma}[Wilson form of the single-term weights]\label{lem:wilson}
With this notation,
\begin{align}
|\Gam(\tfrac23+i\s)|^6\cosh\pi\s
&=\tfrac14\,W(\s;\tfrac23,\tfrac23,\tfrac23,0),\notag\\
\s^2\,|\Gam(\tfrac23+i\s)|^6\cosh\pi\s
&=\tfrac14\,W(\s;\tfrac23,\tfrac23,\tfrac23,1),
\label{eq:wilsonform}
\end{align}
and $|\Gam(\tfrac34+i\s)|^4=\tfrac1{4\pi}\,W(\s;\tfrac34,\tfrac34,0,\tfrac12)$.
\end{lemma}
\begin{proof}
By the duplication formula
$\Gam(i\s)\Gam(\tfrac12+i\s)=2^{1-2i\s}\sqrt\pi\,\Gam(2i\s)$ and
$|\Gam(\frac12+i\s)|^2=\pi/\cosh\pi\s$,
\[
\frac{|\Gam(i\s)|^2}{|\Gam(2i\s)|^2}
=\frac{4\pi}{|\Gam(\tfrac12+i\s)|^2}=4\cosh\pi\s,
\qquad
\frac{|\Gam(i\s)\Gam(\tfrac12+i\s)|^2}{|\Gam(2i\s)|^2}=4\pi .
\]
The first ratio gives $W(\s;\tfrac23,\tfrac23,\tfrac23,0)=4\cosh\pi\s\,|\Gam(\tfrac23+i\s)|^6$.
Replacing the last parameter $0$ by $1$ replaces $\Gam(i\s)$ by $\Gam(1+i\s)=i\s\Gam(i\s)$
and multiplies the weight by $\s^2$.  The second ratio gives
$W(\s;\tfrac34,\tfrac34,0,\tfrac12)=4\pi|\Gam(\tfrac34+i\s)|^4$.
\end{proof}

\begin{theorem}[{\cite[Cor.~1.7]{CTZ21}}; cf.\ {\cite[Ch.~12, Entry~35]{BerndtII}}, {\cite{Mas91}}]\label{thm:c29}
The coefficients of \eqref{eq:cf} at $\b=\tfrac29$, i.e.\ for
$\Phi(w,\tfrac29)=[\Gam(w+\tfrac23)/\Gam(w+\tfrac13)]^3$, are
\begin{equation}\label{eq:c29}
c_1=\frac1{27},\qquad
c_k\Bigl(\frac29\Bigr)=
\begin{cases}
\dfrac{(3k-2)^3}{432\,(k-1)}, & k\ \text{even},\\[2ex]
\dfrac{(3k-1)^3}{432\,k}, & k\ \text{odd},\ k\ge3 .
\end{cases}
\end{equation}
\end{theorem}
\begin{proof}
Let $p_k$ be the monic orthogonal polynomials of the symmetric measure $\rho_{2/9}$, with
$p_{k+1}=\s p_k-\lambda_kp_{k-1}$ and $\lambda_k=c_{k+1}$.  They split as
$p_{2n}(\s)=Q_n(\s^2)$, $p_{2n+1}(\s)=\s\,R_n(\s^2)$, where $Q_n$ are the monic orthogonal
polynomials of the pushforward $\nu$ of $\rho_{2/9}$ under $t=\s^2$, and $R_n$ those of
$t\,\dd\nu(t)$: for $0\le j<n$,
\begin{align*}
 \int_0^\infty Q_n(t)t^j\,\dd\nu(t)&=\int_{\mathbb R}p_{2n}(\s)\s^{2j}\,\dd\rho_{2/9}(\s)=0,\\
 \int_0^\infty R_n(t)t^{j+1}\,\dd\nu(t)&=\int_{\mathbb R}p_{2n+1}(\s)\s^{2j+1}\,\dd\rho_{2/9}(\s)=0.
\end{align*}
Applying the symmetric recurrence twice and using
$\s p_{2n-1}=p_{2n}+\lambda_{2n-1}p_{2n-2}$ gives, for $n\ge1$,
$p_{2n+2}=(\s^2-\lambda_{2n}-\lambda_{2n+1})p_{2n}-\lambda_{2n}\lambda_{2n-1}p_{2n-2}$.
Thus $Q_{n+1}(t)=(t-b_n)Q_n(t)-\omega_nQ_{n-1}(t)$ with
\begin{equation}\label{eq:bisect}
\begin{aligned}
 b_0&=\lambda_1,\\
 b_n&=\lambda_{2n}+\lambda_{2n+1} &&(n\ge1),\\
 \omega_n&=\lambda_{2n-1}\lambda_{2n} &&(n\ge1),
\end{aligned}
\end{equation}
where $b_0=\lambda_1$ follows from $p_2(\s)=\s^2-\lambda_1$.

Put $K=3\sqrt3/(8\pi^4)$ and
\[
 W_0(\s)=W(\s;\tfrac23,\tfrac23,\tfrac23,0),\qquad
 W_1(\s)=W(\s;\tfrac23,\tfrac23,\tfrac23,1).
\]
By Lemma~\ref{lem:wilson} and \eqref{eq:r29}, $r_{2/9}=KW_0/4$.  Hence, for every
polynomial $f$,
\begin{align*}
 \int_0^\infty f(t)\,\dd\nu(t)
 &=\frac K2\int_0^\infty f(\s^2)W_0(\s)\,\dd\s,\\
 \int_0^\infty f(t)t\,\dd\nu(t)
 &=\frac K2\int_0^\infty f(\s^2)W_1(\s)\,\dd\s.
\end{align*}
Thus $Q_n$ and $R_n$ are monic Wilson polynomials in $t=\s^2$, with the parameters of
$W_0$ and $W_1$, respectively.  The monic Wilson recurrence may be
used at the boundary parameter value $a_4=0$ by continuity from positive values.  For
$0\le a_4\le\tfrac12$ and $|\s|\ge1$, Stirling's bound gives
$|\Gam(a_4+i\s)|^2\le Ce^{-\pi|\s|}$ uniformly in $a_4$, and
$|\Gam(2i\s)|^{-2}=2|\s|\sinh(2\pi|\s|)/\pi\le C|\s|\,e^{2\pi|\s|}$.  Near $\s=0$ the pole
of $\Gam(a_4+i\s)$ is cancelled uniformly by $\Gam(2i\s)^{-1}$.  Indeed,
\[
 \frac{\Gam(a+i\s)}{\Gam(2i\s)}
 =\frac{2i\s}{a+i\s}\,
  \frac{\Gam(1+a+i\s)}{\Gam(1+2i\s)},
 \qquad 0\le a\le\tfrac12,\quad (a,\s)\ne(0,0),
\]
where the first factor has modulus at most $2$ and the second is uniformly bounded near
$(a,\s)=(0,0)$.  At $a=0$, the value at $\s=0$ is the one-variable continuous extension
in $\s$.  Hence, for each fixed moment order $N$, the moment integrand of
$\tfrac14W(\cdot;\tfrac23,\tfrac23,\tfrac23,a_4)$ is dominated, uniformly for
$a_4\in[0,\tfrac12]$, by $C_N\s^{2N}(1+\s^2)e^{-2\pi|\s|}$.  Dominated convergence shows
that the moments, and therefore the recurrence coefficients (ratios of Hankel
determinants with positive limits), are continuous at $a_4=0$.

The monic Wilson recurrence has $b_n=\mathcal A_n+\mathcal C_n-a_1^2$ and
$\omega_n=\mathcal A_{n-1}\mathcal C_n$, with $\mathcal A_n,\mathcal C_n$ as in
\cite[\S9.1, (9.1.4)--(9.1.5)]{KLS}.  Since Wilson polynomials are symmetric in their
parameters, we list them as $(a_1,a_2,a_3,a_4)=(0,\tfrac23,\tfrac23,\tfrac23)$, so that
the boundary parameter, $a_4$ above, is now $a_1$, $a_1^2=0$ and
\[
\begin{aligned}
 \mathcal A_n&=\frac{(3n+2)^3}{54(2n+1)} &&(n\ge0),\\
 \mathcal C_n&=\frac{(3n+1)^3}{54(2n+1)} &&(n\ge1),
\end{aligned}
\]
while $\mathcal C_0=0$.  Indeed, the uncancelled Wilson formula gives $\mathcal C_0=0$
for $a_1>0$, and hence also in the boundary limit $a_1\downarrow0$; the displayed reduced
formula for $\mathcal C_n$ is not valid at $n=0$.  Consequently
\[
\begin{aligned}
 b_0&=\mathcal A_0=\frac4{27},\\
 b_n&=\mathcal A_n+\mathcal C_n=\frac{3n^2+3n+1}{6} &&(n\ge1),\\
 \omega_n&=\frac{(9n^2-1)^3}{2916\,(4n^2-1)} &&(n\ge1).
\end{aligned}
\]

It remains to undo the bisection.  First, $c_1=\int\dd\rho_{2/9}=\b/6=\frac1{27}$.  The
relations \eqref{eq:bisect} determine every $\lambda_k$ recursively:
\[
 \lambda_1=b_0,\qquad
 \lambda_{2n}=\frac{\omega_n}{\lambda_{2n-1}},\qquad
 \lambda_{2n+1}=b_n-\lambda_{2n}\quad(n\ge1).
\]
They are solved by $\lambda_{2n-1}=\mathcal A_{n-1}$
and $\lambda_{2n}=\mathcal C_n$, by induction: $\lambda_1=\mathcal A_0$, and if
$\lambda_{2n-1}=\mathcal A_{n-1}$, then $\lambda_{2n}=\mathcal C_n$ and
$\lambda_{2n+1}=\mathcal A_n+\mathcal C_n-\mathcal C_n=\mathcal A_n$.  That is,
\begin{equation}\label{eq:lambda29}
\begin{aligned}
 \lambda_{2n-1}&=\frac{(3n-1)^3}{54(2n-1)},\\
 \lambda_{2n}&=\frac{(3n+1)^3}{54(2n+1)}
\end{aligned}
\qquad(n\ge1).
\end{equation}
As a check on the odd part, $R_1(t)=t-\lambda_1-\lambda_2$ with
$\lambda_1+\lambda_2=\tfrac4{27}+\tfrac{32}{81}=\tfrac{44}{81}$, which is the first
coefficient $\mathcal A_0-a_1^2=\tfrac{125}{81}-1$ of the monic Wilson recurrence for the
parameters $(1,\tfrac23,\tfrac23,\tfrac23)$ of $R_n$.  Finally $c_{2n}=\lambda_{2n-1}$ and
$c_{2n+1}=\lambda_{2n}$, and writing $k$ for $2n$ and $2n+1$ in \eqref{eq:lambda29} gives
\eqref{eq:c29}.
\end{proof}

At the Brouncker point the coefficients are squares, while at $\b=\frac29$ they are cubes of
linear factors over a parity-dependent denominator.  In \eqref{eq:lambda29},
$\lambda_{2n-1},\lambda_{2n}\sim n^2/4$, in agreement with Theorem~\ref{thm:carrier}.  The
theorem also gives the residual \eqref{eq:resid} explicitly:
\[
64c_k-(2k-1)^2=
\begin{cases}
\dfrac13+\dfrac4{27(k-1)}, & k\ge2\ \textup{even},\\[2ex]
\dfrac13-\dfrac4{27k}, & k\ge3\ \textup{odd},
\end{cases}
\]
so $R_k(\tfrac29)\to\tfrac35$ in both parities.

\begin{nremark}[Ramanujan's Entries~35 and~33]\label{rem:entry35}
Take Berndt's parameters $\ell=m=n=\tfrac13$ (not the ladder index $m=3$) and $x=2w$.  Then
the quotient $P$ of Entry~35 in Chapter~12
\cite[pp.~156--157, first equality in (35.1)]{BerndtII} (see also
\cite[(4.7.21)--(4.7.22)]{LW}) becomes $P=w/\Phi(w,\tfrac29)$.  Hence
$(1-P)/(1+P)=(\Phi-w)/(\Phi+w)$, and the partial numerators $4(\tfrac19-k^2)^3$ of
Entry~35 are the cubes.  After an equivalence transformation this fraction is the even
contraction of \eqref{eq:cf} at $\b=\tfrac29$, with the co-recursive shift
$b_0\mapsto b_0+c_1/2$ of the data in the proof above, and undoing the contraction gives
\eqref{eq:c29}.  Berndt attributes the first proof of Entry~35 to Watson, with the
non-integral case justified by Jacobsen \cite[p.~157]{BerndtII}.  Masson
\cite[\S5, Case~I, (19)--(21), Thm~3]{Mas91} proved Entry~35 with the Wilson recurrence in
the exceptional case in which the first coefficient is defined by a limit, and this limit
is the above shift of $b_0$; his formulas agree with \eqref{eq:c29} and
\eqref{eq:lambda29} at this point (cf.\ \cite[\S5, Comment~(d), \S6]{Mas91}).  Cao,
Tanigawa and Zhai place their fractions alongside Entries~34--35 and Masson's work
\cite[\S1 and Remark~2.4]{CTZ21}.

The Brouncker point has the analogous companion in Entry~33 \cite[p.~155]{BerndtII}, the
two-parameter limiting case of Entry~35.  Its left side is $(A-B)/(A+B)$ with
$A=\Gam(\frac12(x+m+n+1))\Gam(\frac12(x-m-n+1))$ and
$B=\Gam(\frac12(x+m-n+1))\Gam(\frac12(x-m+n+1))$.  With Berndt's $x=2w$, $m=d$, $n=q$
(again not the ladder index) one has $A/B=[\Phi(w+\frac q2,\b)/\Phi(w-\frac q2,\b)]^d$.
Hence, for every $\b>0$ and $w>\frac q2>0$, the function
$T_q(w):=\tanh\bigl(\tfrac d2\log[\Phi(w+\tfrac q2,\b)/\Phi(w-\tfrac q2,\b)]\bigr)$
satisfies
\[
 T_q(w)
 =\cfrac{dq}{2w+\cfrac{(d^2-1)(q^2-1)}{3\cdot 2w+\cfrac{(d^2-4)(q^2-4)}{5\cdot 2w+\ddots}}}
 =\cfrac{dq}{2w+\K_{k=1}^{\infty}\dfrac{(d^2-k^2)(q^2-k^2)}{(2k+1)\,2w}},
\]
with partial numerators symmetric in $d$ and $q$.  At $\b=\tfrac3{16}$ and $q=\tfrac12$,
after the shift $w\mapsto w-\tfrac14$, the identity
$\Phi(w-\tfrac12,\tfrac3{16})\,\Phi(w,\tfrac3{16})=(w-\tfrac14)^2$ turns this into
\[
 \frac{\Phi(w,\frac3{16})-(w-\frac14)}{\Phi(w,\frac3{16})+(w-\frac14)}
 =\cfrac{1/4}{2w-\frac12+\cfrac{(1^2-\frac14)^2}{3(2w-\frac12)+\cfrac{(2^2-\frac14)^2}{5(2w-\frac12)+\ddots}}}
 \qquad(w>\tfrac12),
\]
whose partial numerators are squares where Entry~35 at $\b=\tfrac29$ has cubes.
\end{nremark}

\section{Singularities of the density and non-classicality}\label{sec:classical}
This section describes the analytic continuation of $r_\b$ off the real axis and uses it to
show that the two exact cases of Section~\ref{sec:ladder} are the only ones of the
classical kinds considered there.  The classification uses only parts (i), (iii) and (iv)
of the lemma; parts (ii) and (v), the zero-free regions and the tail of $(\log r_\b)'$, are
not needed below and are recorded as the analytic input for a finer study of the
recurrence coefficients.

\subsection{The analytic structure of \texorpdfstring{$r_\b$}{r-beta}}
Since $\Phi$ is real on $(0,\infty)$, $\overline{\Phi(i\s)}=\Phi(-i\s)$ for real $\s$, and
$r_\b$ continues to
\begin{equation}\label{eq:rtilde}
 \tilde r(\s):=\tfrac1{2\pi}\bigl[\Phi(i\s,\b)+\Phi(-i\s,\b)\bigr].
\end{equation}
We write $r_\b$ also for $\tilde r$ when no confusion can arise.  Let $\delta_+:=\delta$ for
$\b>\frac14$ and $\delta_+:=0$ otherwise, and fix $X_1=X_1(\b)$ with
\begin{equation}\label{eq:X1}
 X_1\ge1+3\delta_+,\qquad
 e^{-2\pi X_1}\le\min\Bigl\{\tfrac13\min\{1,C_\b\}\,e^{-4\pi\delta_+},\ \tfrac16e^{-2\pi\delta_+}\Bigr\}.
\end{equation}

\begin{lemma}[Analytic structure of $r_\b$]\label{lem:A}
Let $\b>0$ and $Q:=-\log r_\b$.

\textup{(i)} For $0<\b<\frac14$, $\tilde r$ is analytic on
$\mathbb C\setminus\bigl(i[\b_2,\infty)\cup-i[\b_2,\infty)\bigr)$.  At $\b=\frac14$ it is
analytic off the points $\pm i(\frac12+k)$, $k\ge0$.  For $\b>\frac14$ it is analytic off
the four vertical rays $\{\pm\delta\pm iy:\ y\ge\frac12\}$; in particular on the strip
$|\im\s|<\frac12$ and on $|\re\s|>\delta$.

\textup{(ii)} $\tilde r$ has no zeros in the strip $\{|\im\s|<\frac12\}$ \textup(with the
slits of \textup{(i)} removed for $\b<\frac14$\textup), and none in the half-planes
$|\re\s|\ge X_1$.  Consequently $1/r_\b$ and $Q'=-r_\b'/r_\b$ are analytic on
\[
 \Omega:=\bigl(\{|\im\s|<\tfrac12\}\cup\{|\re\s|\ge X_1\}\bigr)\setminus
 \bigl(i[\b_2,\infty)\cup-i[\b_2,\infty)\bigr)
\]
\textup(for $\b\ge\frac14$ read $\Omega=\{|\im\s|<\frac12\}\cup\{|\re\s|\ge X_1\}$\textup).

\textup{(iii)} Let $0<\b<\frac14$.  Near $i\b_2$,
$\tilde r(\s)=\mathcal A(\s)+(\s-i\b_2)^{m}\mathcal B(\s)$ with $\mathcal A,\mathcal B$
analytic near $i\b_2$, $\mathcal A(i\b_2)=\Phi(\b_2)/(2\pi)>0$ and $\mathcal B(i\b_2)\ne0$.
If $m\notin\mathbb Z$, then $i\b_2$ is a branch point of $\tilde r$.  Since $m>1$, the
functions $\tilde r$, $1/\tilde r$ and $Q'$ extend continuously from $\Omega$ to $i\b_2$.

\textup{(iv)} If $m\in\mathbb Z$, $m\ge2$, then $\tilde r$ is meromorphic on
$\mathbb C$, and it has a pole of order exactly $m$ at $\s=i\b_1$.  At $\b=\frac14$,
$\tilde r$ has an essential singularity at $\s=\frac i2$.  For $\b>\frac14$, $\tilde r$ has
branch points at $\s=\delta+\frac i2$ and $\s=-\delta+\frac i2$.  Near these points,
respectively,
\[
 \tilde r=\mathcal A(\s)+(\s-\delta-\tfrac i2)^{-i/(2\delta)}\mathcal B(\s)
 \quad\hbox{and}\quad
 \tilde r=\mathcal A(\s)+(\s+\delta-\tfrac i2)^{i/(2\delta)}\mathcal B(\s),
\]
with $\mathcal A=\Phi(-i\s)/(2\pi)$ and $\mathcal B$ analytic and nonzero there.

\textup{(v)} On $\mathcal S:=\{\re\s\ge X_1,\ |\im\s|\le\re\s\}$,
\begin{equation}\label{eq:Qtail}
 Q'(\s)=2\pi-\frac1\s+\varrho_Q(\s),\qquad|\varrho_Q(\s)|\le C_Q|\s|^{-3},
\end{equation}
with a constant $C_Q=C_Q(\b)$.  On the real axis $Q'$ is odd and bounded.
\end{lemma}

\begin{proof}
(i) For $0<\b<\frac14$, $\Phi$ is analytic on $\mathbb C\setminus(-\infty,-\b_2]$, so
$\Phi(i\s)$ is analytic off $i[\b_2,\infty)$ and $\Phi(-i\s)$ off $-i[\b_2,\infty)$.  For
$\b>\frac14$ the singularities of $\Phi$ lie on the slits $(-\infty,-\frac12\mp i\delta]$,
whose images under $z=\pm i\s$ are the four vertical rays.  At $\b=\frac14$,
$\Phi=e^{\psi(z+1/2)}$ is singular only at the poles $z=-\frac12-k$ of $\psi$.

(ii) The reflection formula $\Gam(w)\Gam(1-w)=\pi/\sin\pi w$ and $\b_1+\b_2=1$ give
$\Phi(z)^d/\Phi(-z)^d=\sin\pi(z+\b_2)/\sin\pi(z+\b_1)$, hence
\begin{equation}\label{eq:Gform}
 \tilde r(\s)=\tfrac1{2\pi}\Phi(-i\s)\bigl(1+e^{G(\s)}\bigr),\qquad
 G(\s)=\tfrac1d\bigl[\log\sin\pi(\b_2+i\s)-\log\sin\pi(\b_1+i\s)\bigr],
\end{equation}
with $G(0)=0$ and the branch continued along paths in the domain of (i).  A zero of
$\tilde r$ where $\Phi(-i\s)\ne0$ requires $e^G=-1$, hence $|e^G|=1$.  For $\b<\frac14$
($d$ real), $|e^G|=|\sin\pi(\b_2+i\s)/\sin\pi(\b_1+i\s)|^{1/d}$ for every branch.  With
$\s=x+iy$ and $|\sin\pi(u+iv)|^2=\frac12(\cosh2\pi v-\cos2\pi u)$, the condition becomes
$\cos2\pi(\b_2-y)=\cos2\pi(\b_1-y)$, that is (as $0<d<1$), $y\in\frac12\mathbb Z$.  On
$y=0$ one has $\tilde r=r_\b>0$.  Since $\Phi(-i\s)$ is analytic and zero-free for
$\im\s>-\b_2$, there is no zero with $0\le y<\frac12$, and by symmetry none with
$|y|<\frac12$.  For $\b>\frac14$,
$\sin\pi(\frac12-y+iv)=\cos\pi y\cosh\pi v+i\sin\pi y\sinh\pi v$ has positive real part for
$|y|<\frac12$, and the continuous logarithms are principal.  Then $|e^G|=1$ means
$\arctan(\tan\pi y\tanh\pi(x-\delta))=\arctan(\tan\pi y\tanh\pi(x+\delta))$, that is,
$y=0$.  At $\b=\frac14$ the ratio is $\Phi(i\s)/\Phi(-i\s)=e^{i\pi\tanh\pi\s}$, and a
zero needs $\tanh\pi\s\in2\mathbb Z+1$, which is impossible for $|y|<\frac12$: $\tanh\zeta=c$
with real $|c|\ge1$ forces $e^{2\zeta}=(1+c)/(1-c)<0$ (the values $c=\pm1$ are never
attained), i.e.\ $\im\zeta\in\frac\pi2+\pi\mathbb Z$, and with $\zeta=\pi\s$ this is
$y\in\frac12+\mathbb Z$.

\emph{Half-planes.}  Let $\re\s\ge X_1$ (the half-plane $\re\s\le-X_1$ follows, since
$\tilde r$ is even), $q=e^{-2\pi\s}$, $\varepsilon'=|q|$, and
$\mathcal E(b)=e^{2\pi ib}q$ for $b$ on the segment $[\b_2,\b_1]$, so that
$|\mathcal E(b)|\le e^{2\pi\delta_+}\varepsilon'\le\frac13$.  Writing
$\sin\pi w=-\frac1{2i}e^{-i\pi w}(1-e^{2\pi iw})$, we get $e^{G}=e^{i\pi}e^{L}$ with
\begin{equation}\label{eq:L}
 L=\frac1d\bigl[\log(1-\mathcal E(\b_2))-\log(1-\mathcal E(\b_1))\bigr]
 =\frac{2\pi i}d\int_{\b_2}^{\b_1}\frac{\mathcal E(b)}{1-\mathcal E(b)}\,\dd b
\end{equation}
(principal logarithms).  The constant $e^{i\pi}$ is fixed by the positive real axis, where
$\Phi(i\s)/\Phi(-i\s)=e^{2i\arg\Phi(i\s)}$ and $\arg\Phi(i\s)\to\frac\pi2$ by Theorem~A.
At $\b=\frac14$ ($d=0$) one has $e^G=\Phi(i\s)/\Phi(-i\s)=e^{i\pi\tanh\pi\s}$ and
$\tanh\pi\s=1-2q/(1+q)$, so $e^G=e^{i\pi}e^L$ with $L=-2\pi i\,q/(1+q)$, which is the limit
$d\to0$ of \eqref{eq:L} \textup($\mathcal E(\frac12)=-q$\textup); the estimates below hold
verbatim with $C_{1/4}=1$, and in part~(v) $\lambda(0)=-2\pi i$.  The
leading term of $L$ is $\frac{2\pi i}d\int\mathcal E=-\frac{2i\sin\pi d}{d}\,q$, of modulus
$2\pi C_\b\varepsilon'$, and the remainder is at most
$2\pi e^{4\pi\delta_+}\varepsilon'^2/(1-e^{2\pi\delta_+}\varepsilon')\le3\pi
e^{4\pi\delta_+}\varepsilon'^2$.  By \eqref{eq:X1} the leading term dominates the remainder,
and $|L|\le\frac\pi3+\frac\pi6<2\pi$ (for $\b>\frac14$ use
$C_\b e^{-2\pi\delta}\le(1-e^{-4\pi\delta})/(4\pi\delta)\le1$).  So $0<|L|<2\pi$ and
$1+e^G=1-e^L\ne0$.  Together with (i) this gives the analyticity of $1/\tilde r$ and $Q'$
on $\Omega$.

(iii) $\Phi(-i\s)$ is analytic at $i\b_2$ with value $\Phi(\b_2)>0$.  Near $z=-\b_2$,
$\Gam(z+\b_1)/\Gam(z+\b_2)=(z+\b_2)g(z)$ with $g$ analytic and $g(-\b_2)=\Gam(d)\ne0$.  With
$z=i\s$ and $z+\b_2=i(\s-i\b_2)$ this gives
$\Phi(i\s)=(\s-i\b_2)^{m}\mathcal B_1(\s)$, $\mathcal B_1(i\b_2)=[i\,\Gam(d)]^{m}\ne0$, with
the branch of the power continued from the real axis.  This is the stated form with
$\mathcal A=\Phi(-i\s)/(2\pi)$ and $\mathcal B=\mathcal B_1/(2\pi)$.  For
$m\notin\mathbb Z$ the term $(\s-i\b_2)^m\mathcal B(\s)$ is not single-valued around
$i\b_2$, so $i\b_2$ is a branch point.  As $m>1$, $\tilde r'$ is continuous at $i\b_2$ and
$\tilde r(i\b_2)=\mathcal A(i\b_2)>0$.

(iv) For integer $m$, $\Phi=[\Gam(z+\b_1)/\Gam(z+\b_2)]^{m}$ is meromorphic.  At
$z=-\b_1$ the numerator has a simple pole, while $\Gam(z+\b_2)=\Gam(-d)$ is finite and
nonzero.  So $\Phi$ has a pole of order exactly $m$ at $z=-\b_1$, and $\tilde r$ has a pole
of order $m$ at $\s=i\b_1$, where $\Phi(-i\s)=\Phi(\b_1)$ is finite.  At $\b=\frac14$,
$\psi(z+\tfrac12)\sim-(z+\tfrac12)^{-1}$ at $z=-\frac12$, so $\Phi=e^{\psi(z+1/2)}$ has an
essential singularity there, and $\Phi(-i\s)$ is analytic at $\s=\frac i2$.  For
$\b>\frac14$, near $z_0=-\frac12-i\delta$ we have $\log\Gam(z+\b_1)=-\log(z-z_0)+O(1)$, while
$\log\Gam(z+\b_2)$ is analytic, so $\Phi(z)=(z-z_0)^{i/(2\delta)}e^{h(z)}$ with $h$ analytic
at $z_0$; similarly $\Phi(z)=(z-\bar z_0)^{-i/(2\delta)}e^{\tilde h(z)}$ near $\bar z_0$.
The exponents are not real, so these are branch points: continuation once around $z_0$
multiplies $\Phi$ by $e^{-\pi/\delta}\ne1$.  In the variable $\s$ they lie at
$\s=\mp\delta+\frac i2$, and there $\Phi(-i\s)$ is analytic, since $\re(-i\s)=\frac12$; so
$\tilde r=\Phi(-i\s)/(2\pi)+\Phi(i\s)/(2\pi)$ has the stated form.

(v) By \eqref{eq:Gform} and (ii), $Q=\log2\pi-\log\Phi(-i\s)-\log(1-e^L)$ on $\mathcal S$.
First, $\frac{\dd}{\dd\s}\log\Phi(-i\s)=-i\Delta(-i\s)$ with
$\Delta(z)=\Phi'(z)/\Phi(z)=(\psi(z+\b_1)-\psi(z+\b_2))/d$.  For $\s\in\mathcal S$ and
$z=-i\s$ we have $|z|\ge X_1$ and $|\im z|=\re\s\ge|z|/\sqrt2$.  On the disc
$|\zeta-z|\le|z|/4$ this gives $|\im\zeta|\ge0.45|z|\ge0.36|\zeta|$ and
$|\im\zeta|\ge0.45X_1>\delta_+$ by \eqref{eq:X1}.  Therefore these discs avoid the poles of
$\Delta$ (which have $|\im|\le\delta_+$) and lie in a fixed closed subsector of the cut
plane, where \eqref{eq:logPhi-expansion} holds uniformly.  Cauchy's estimate for the
derivative on these discs gives $|\Delta(z)-1/z|\le C_\Delta|z|^{-3}$ for large $|z|$; on
the remaining bounded part the same bound holds with a larger constant, since $\Delta$ is
continuous there.  Therefore
$-\frac{\dd}{\dd\s}\log\Phi(-i\s)=-\frac1\s+O(C_\Delta|\s|^{-3})$.  Second, $L=q\lambda(q)$ with
$\lambda$ analytic on $|q|\le\varepsilon_1:=\frac13e^{-2\pi\delta_+}$ and
$\lambda(0)=-2i\sin(\pi d)/d\neq0$.  On that disc $|\mathcal E(b)|\le\frac13$, so
$|L|\le\pi<2\pi$ by \eqref{eq:L}.  Hence
\[
 1-e^L=-q\lambda(q)n(q),\qquad
 n(q)=\frac{e^{L(q)}-1}{L(q)},\qquad n(0)=1.
\]
The leading-term estimate used in part~(ii), together with \eqref{eq:X1}, gives
$|\lambda(q)|\ge\frac12|\lambda(0)|$ for the values $q=e^{-2\pi\s}$ with
$\s\in\mathcal S$.  Moreover, uniformly there,
\[
 \lambda(q)=\lambda(0)+O_\b(q),\quad \lambda'(q)=O_\b(1),\quad
 n(q)=1+O_\b(q),\quad n'(q)=O_\b(1).
\]
The function $n$ is bounded away from zero there: its only possible zeros require a
nonzero value $L\in2\pi i\mathbb Z$, whereas $|L|<2\pi$.  Direct logarithmic
differentiation, without choosing a logarithm of $\lambda n$ on the larger disc, gives
\[
 -\frac{\dd}{\dd\s}\log(1-e^L)
 =2\pi+2\pi q\left(\frac{\lambda'(q)}{\lambda(q)}+\frac{n'(q)}{n(q)}\right)
 =2\pi+O_\b(|q|).
\]
Since $|\s|\le\sqrt2\re\s$ on $\mathcal S$,
$e^{-2\pi\re\s}\le2^{3/2}(3/(2\pi e))^3|\s|^{-3}$, and \eqref{eq:Qtail} holds with
$C_Q=C_Q(\b)$.  On the real axis $Q'$ is continuous, odd,
and bounded by \eqref{eq:Qtail}.
\end{proof}

For $0<\b\le\frac14$ one has $|e^G|=1$ on the line $\im\s=\frac12$ (away from the
singular points), while for $\b>\frac14$ this holds only for $|\re\s|>\delta$, and
$|e^G|=e^{-\pi/(2\delta)}$ for $|\re\s|<\delta$.  So $\tilde r$ may vanish on this line;
for example $\tilde r(\frac i2)=0$ at $\b=\frac29$, by \eqref{eq:r29}.

\subsection{Non-classicality in the variable \texorpdfstring{$\s$}{sigma}}
Here a spectral measure is called \emph{classical in $\s$} if its density equals, up to a
positive constant and a dilation $\s\mapsto\kappa\s$, a Meixner--Pollaczek or continuous
Hahn weight \eqref{eq:mp-weight}, \eqref{eq:ch-weight}.  These are the continuous
hypergeometric weights on the whole line that are relevant to an even density with the
edge law \eqref{eq:edge}: the Hermite weight decays like $e^{-\s^2}$ and the pseudo-Jacobi
weight \cite[\S9.9]{KLS} only algebraically.  The definition does not exclude a classical
interpretation after a nonlinear change of variable, as at $\b=\frac29$.

\begin{theorem}\label{thm:notclassical}
For $\b>0$ the spectral measure $\rho_\b$ is of Meixner--Pollaczek or
continuous Hahn type in the variable $\s$ \emph{only} at the Brouncker point
$\b=\tfrac3{16}$.
\end{theorem}
\begin{proof}
\emph{Step 1: the classical weights are meromorphic with poles of order $\le2$, also after
a dilation.}  For the continuous Hahn weight \eqref{eq:ch-weight}, each gamma factor has
only simple poles; in the upper half-plane only the first two factors can have poles, and
in the lower half-plane only the last two, so coincidences produce poles of order at most
two; the same holds for the second admissible choice of parameters in \cite[\S9.4]{KLS},
where $\Gam(a+i\s)$ and $\Gam(\bar a+i\s)$ carry the poles in the upper half-plane.  The
Brouncker measure is the double-pole case $a=b=\tfrac34$.  The symmetric
Meixner--Pollaczek weight \eqref{eq:mp-weight} has simple poles at $\s=\pm i(\lambda+k)$,
and a tilt $e^{(2\phi-\pi)\s}$ is entire.  If $W$ is one of these weights and
$\kappa>0$, then $W(\kappa\s)$ is meromorphic with the poles of $W$ divided by $\kappa$ and
the same multiplicities.  Dilations must be included, since a Meixner--Pollaczek weight
has edge rate $e^{-\pi|\s|}$ and a dilation can change it to $e^{-2\pi|\s|}$.

\emph{Step 2: the singular point of $\tilde r$.}  By Lemma~\ref{lem:A}, $\tilde r$ has a
singular point $\s_*$ in the upper half-plane of one of the following kinds: a branch point
at $i\b_2$ if $0<\b<\frac14$ and $m\notin\mathbb Z$ (part (iii)); a pole of order $m\ge3$ at
$i\b_1$ if $m\in\mathbb Z$, $m\ge3$ (part (iv)); an essential singularity at $\frac i2$ if
$\b=\frac14$; branch points at $\pm\delta+\frac i2$ if $\b>\frac14$.  Only $m=2$, i.e.\
$\b=\tfrac3{16}$, is left, where $\tilde r$ has poles of order $2$, and
Proposition~\ref{prop:brou} shows that $\rho_{3/16}$ is continuous Hahn.

\emph{Step 3: conclusion.}  For any other $\b>0$, suppose $r_\b$ agreed on $\mathbb R$ with
a constant multiple of a possibly dilated classical weight $W$.  Remove from the plane the
closed vertical ray $\{\s_0+iy:y\ge0\}$ for every singular point $\s_0$ of $\tilde r$ or
$W$ in the upper half-plane, and $\{\s_0-iy:y\ge0\}$ for those in the lower half-plane.  The
remaining set $D$ is connected and contains $\mathbb R$, since from any point of $D$ the
vertical segment to $\mathbb R$ stays in $D$.  Both $\tilde r$ and $W$ are analytic on $D$,
because the slits and rays of Lemma~\ref{lem:A}(i) lie in the removed set (for integer $m$,
$\tilde r$ is meromorphic and its only singular points on $\pm i[\b_2,\infty)$ are the poles
$\pm i(\b_1+n)$).  By the identity theorem $\tilde r=W$ on $D$.  Fix the vertical line
through $\s_*$ and let $\s_0$ be the lowest singular point of $\tilde r$ or $W$ on it in the
upper half-plane (it exists, since on this line these singular points form a nonempty
closed set at a positive distance from $\mathbb R$: those of $W$ are isolated, and those of
$\tilde r$ lie in $\im\s\ge\b_2$ for $\b<\frac14$ and in $\im\s\ge\frac12$ otherwise, by
Lemma~\ref{lem:A}(i)).  Near
$\s_0$, $D$ contains a punctured disc minus the upward ray, so $\tilde r$ and $W$ have the
same local behaviour at $\s_0$.  This is impossible: either one of them is analytic at
$\s_0$ while the other is singular, or $\tilde r$ has a branch point, a pole of order
$\ge3$ or an essential singularity at a point where $W$ has at most a double pole.
\end{proof}

\subsection{The rest of the ladder: \texorpdfstring{$m\ge4$}{m >= 4}}
The cases $m=2,3$ are exceptional because the trigonometric factor in
\eqref{eq:ladderdens} reduces to a single term.  For $m\ge4$ it has at least two, see
\eqref{eq:harmonics} and \eqref{eq:m4}, and the one-family reduction of Lemma~\ref{lem:wilson} no longer applies.
The next proposition shows that this is not a limitation of the method.  Here a Wilson
weight is $W(\kappa\s;a_1,\dots,a_4)$ with a dilation $\kappa>0$, with at most one
parameter equal to zero and all other parameters having positive real parts, so that the
Wilson measure is locally integrable and has no discrete masses.

\begin{proposition}\label{prop:nowilson}
Let $\b>0$ and let $W_j(\s)=W(\kappa_j\s;a_{j1},\dots,a_{j4})$, with $\kappa_j>0$, be
Wilson weights whose parameters have positive real parts, except that at most one
parameter in each weight may be zero.
\textup{(a)} If $\b\notin\{\b^{(2)},\b^{(3)},\b^{(4)}\}$, then $r_\b$ is not, on
$\mathbb R$, a finite sum $\sum_jP_j(\s)W_j(\s)$ with polynomials $P_j$.
\textup{(b)} At $\b=\b^{(4)}=\tfrac{15}{64}$, $r_\b$ is not of the form $P(\s)W_1(\s)$ with
a polynomial $P$.
\end{proposition}
\begin{proof}
A Wilson weight continues to
\[
 \frac{\prod_{i=1}^4\Gam(a_i+i\kappa\s)\Gam(\bar a_i-i\kappa\s)}{\Gam(2i\kappa\s)\Gam(-2i\kappa\s)},
\]
which is meromorphic on $\mathbb C$, since $1/\Gam$ is entire.  For $\im\s>0$ we have
$\re(\bar a_i-i\kappa\s)>0$, so only the four factors $\Gam(a_i+i\kappa\s)$ can be singular
there, each with simple poles.  Hence every finite sum $\sum_jP_jW_j$ is meromorphic on
$\mathbb C$ with poles of order at most $4$ in the upper half-plane.  If it agreed with
$r_\b$ on $\mathbb R$, then, as in Step~3 of the proof of Theorem~\ref{thm:notclassical},
it would have the same local behaviour as $\tilde r$ at the singular point $\s_*$ of
Step~2.  This is impossible: off the ladder $\tilde r$ has a branch point or an essential
singularity there, and for $\b=\b^{(m)}$, $m\ge5$, a pole of order $m\ge5$ at $i\b_1$
(Lemma~\ref{lem:A}(iii), (iv)).

For (b), $\tilde r$ is meromorphic on $\mathbb C$ and, by \eqref{eq:ladderdens} and
\eqref{eq:m4},
\[
 \tilde r(\s)=\pi^{-5}\,\Gam(\tfrac58+i\s)^4\,\Gam(\tfrac58-i\s)^4\,
 \frac{3+2\sqrt2\cosh2\pi\s}{8}.
\]
The last factor vanishes at $\s=\pm u_0+i(n+\tfrac12)$, $n\in\mathbb Z$, where
\[
u_0=\frac1{2\pi}\operatorname{arcosh}\frac3{2\sqrt2}=\frac{\log2}{4\pi}=0.055159\dots .
\]
The
gamma factors are finite and nonzero there, so $\tilde r$ has infinitely many zeros off the
imaginary axis.  Since $\Gam$ has no zeros, $PW_1$ vanishes, apart from the finitely many
zeros of $P$, only where $1/\Gam(\pm2i\kappa\s)=0$, that is on the imaginary axis.  Two
meromorphic functions that agree on $\mathbb R$ agree on $\mathbb C$, so $\tilde r\ne PW_1$.
\end{proof}

The same argument applies to continuous dual Hahn weights, which have three gamma factors:
the poles in the upper half-plane then have order at most $3$, so part~(a) holds for such
weights for all $\b\notin\{\b^{(2)},\b^{(3)}\}$.
For all $m\ge4$ the general results still apply: the coefficients $c_k(\b^{(m)})$ are
positive and have Brouncker growth (Theorem~\ref{thm:carrier}).

\section{The limit \texorpdfstring{$\b\to\infty$}{beta to infinity}}\label{sec:hankel}
For $\b>\tfrac14$ the parameters $\b_{1,2}=\tfrac12\pm i\delta$ are complex conjugate.  This
section shows that, on the scale $w\asymp\sqrt\b$, the function $\Phi$ has an elementary
limit, which sums the leading $\b$-coefficients of the moments and is the Stieltjes
transform of an explicit law on $[-\frac12,\frac12]$.

\begin{theorem}[The limit $\b\to\infty$]\label{thm:gf}
The leading coefficients $\ell_n=[\b^n]A_{2n}(\b)$ have the generating function
\begin{equation}\label{eq:edgeGF}
\sum_{n\ge0}\ell_n\,u^{2n}=G(u):=\sqrt{1+u^2}\,\exp\!\Big(\frac{\arctan u}{u}-1\Big),
\end{equation}
and, for every fixed $u>0$,
\begin{equation}\label{eq:edgelimit}
 \lim_{\b\to\infty}\frac{\Phi(w,\b)}{w}=G(u),\qquad w=\frac{\sqrt\b}u .
\end{equation}
\end{theorem}

The first coefficients are
\[
\begin{aligned}
 \ell_1&=\tfrac16,&
 \ell_2&=-\tfrac{13}{360},&
 \ell_3&=\tfrac{737}{45360},\\
 \ell_4&=-\tfrac{50801}{5443200},&
 \ell_5&=\tfrac{2186809}{359251200}.
\end{aligned}
\]

\begin{proof}
We first determine the top $\b$-coefficient of $e_{2i}$.  For two variables $x,y$,
$(x^{n+1}-y^{n+1})/(x-y)=h_n(x,y):=\sum_{j=0}^n x^{n-j}y^j$.  Since $B_{2i+1}(x)$ is
$x^{2i+1}$ plus terms of degree at most $2i$, the quotient of
$B_{2i+1}(\b_1)-B_{2i+1}(\b_2)$ by $d=\b_1-\b_2$ has top total-degree part
$h_{2i}(\b_1,\b_2)$, and every lower term has total degree at most $2i-1$.  The lower part
is symmetric, hence a polynomial in $\b_1+\b_2=1$ and $\b_1\b_2=\b$, and a monomial
containing $\b^j$ has total degree at least $2j$; so these terms have $\b$-degree at most
$i-1$.  The polynomials $h_n=h_n(\b_1,\b_2)$ have the generating function
$\sum h_nz^n=1/((1-\b_1z)(1-\b_2z))=1/(1-z+\b z^2)$, so $h_n=h_{n-1}-\b h_{n-2}$,
$h_0=h_1=1$, and by induction $h_{2i}$ has degree $i$ in $\b$ and leading coefficient
$(-1)^i$.  Therefore \eqref{eq:logPhi-expansion} gives
\[
 [\b^i]e_{2i}(\b)=\frac{(-1)^{i+1}}{(2i)(2i+1)}=:e_{2i}^{\,\mathrm{lead}},
\]
and $e_{2i}$ has degree at most $i$.  Put $w=\sqrt\b/u$.  Coefficientwise as formal series
in $u$,
\[
 \log\frac{\Phi(w,\b)}w
 \sim\sum_{i\ge1}\frac{e_{2i}(\b)}{\b^i}u^{2i}
 \longrightarrow
 \sum_{i\ge1}e_{2i}^{\,\mathrm{lead}}u^{2i},
\]
since a fixed power $u^{2n}$ involves only the finitely many indices $i\le n$.
Exponentiation gives $\ell_n=[u^{2n}]\exp(\sum_i e_{2i}^{\,\mathrm{lead}}u^{2i})$, and
\[
\sum_{i\ge1}\frac{(-1)^{i+1}}{(2i)(2i+1)}u^{2i}
=\sum_{i\ge1}(-1)^{i+1}u^{2i}\left(\frac1{2i}-\frac1{2i+1}\right)
=\tfrac12\log(1+u^2)+\frac{\arctan u}{u}-1
\]
proves \eqref{eq:edgeGF}.

For \eqref{eq:edgelimit} we use Proposition~B with $v$ replaced by $\b v$:
\[
 \log\frac{\Phi(w,\b)}w=\int_0^\infty\frac{\eta_\b(\b v)\,\dd v}{u^{-2}+v},\qquad
 \eta_\b(\b v)=\frac1{2\pi\delta}\operatorname{artanh}
 \frac{\sinh2\pi\delta}{e^{2\pi\sqrt{\b v}}+\cosh2\pi\delta}.
\]
Let $0<v<1$.  Since $\delta=\sqrt\b\,(1+O(\b^{-1}))$, the argument of artanh is
$1-2e^{-2\pi(\delta-\sqrt{\b v})}(1+o(1))$, and
$\operatorname{artanh}x=\frac12\log((1+x)/(1-x))$ gives
\[
 \eta_\b(\b v)=\frac{\delta-\sqrt{\b v}}{2\delta}+o(1)\longrightarrow\frac12(1-\sqrt v).
\]
For $v>1$ the denominator of the argument is dominated by $e^{2\pi\sqrt{\b v}}$, so the
argument, and with it $\eta_\b(\b v)$, tends to zero.  Moreover $0<\eta_\b\le\tfrac12$, and
for $\b\ge1$ and $v\ge4$ the estimates $\operatorname{artanh}y\le2y$ $(0\le y\le\tfrac12)$
and $\delta\le\sqrt\b$ give $\eta_\b(\b v)\le e^{-2\pi(\sqrt v-1)}$.  By dominated
convergence,
\[
 \log\frac{\Phi(w,\b)}w\longrightarrow\int_0^1\frac{(1-\sqrt v)\,\dd v}{2(u^{-2}+v)}
 =\tfrac12\log(1+u^2)-1+\frac{\arctan u}{u},
\]
where the integral is computed by the substitution $v=y^2$.
\end{proof}

Numerically, at $u=2$ and $\b=10^2,10^4,10^8$ the ratio $\Phi/w$ equals $1.43056$,
$1.4308820$ and $1.430885259$, and the limit is $G(2)=1.4308852592$.

\subsection*{Hankel determinants}
The absolute values of the numerators of $\ell_n$ are
\[
 1,\ 13,\ 737,\ 50801,\ 2186809,\ 25275289087,\ 112921474163,\ \dots .
\]
The Hankel determinants $H_k=\det(\ell_{i+j+1})_{0\le i,j<k}$ are
\[
\begin{aligned}
 H_1&=\tfrac16,\\
 H_2&=\tfrac{3821}{2721600},\\
 H_3&=\tfrac{28386656831}{41064998768640000},\dots .
\end{aligned}
\]
with numerators $1$, $3821$, $28386656831$, $85372541165137331486071,\dots$.  The full
Hankel determinants
$H^{(0)}_k(\b)=\det\bigl(A_{2(i+j)+2}(\b)\bigr)_{0\le i,j<k}$ have degree at most $k^2$
in $\b$ and satisfy the contraction formula (Heilermann's formula, see \cite{Wall})
\begin{equation}\label{eq:Hproduct-general}
H^{(0)}_k(\b)=c_1^k\prod_{n=1}^{k-1}\bigl(c_{2n}c_{2n+1}\bigr)^{k-n}.
\end{equation}
For the proof, pass to the positive moments $\mu_{2n}=(-1)^nA_{2n+2}$; this multiplies row $i$
and column $j$ by $(-1)^i$ and $(-1)^j$, which leaves the determinant unchanged.  The
$\mu_{2n}$ are the moments of the pushforward $\nu_\b$ of $\rho_\b$ under $\s\mapsto\s^2$,
whose monic orthogonal polynomials are the even contractions $Q_n(\s^2)=p_{2n}(\s)$.  As in
the proof of Theorem~\ref{thm:c29}, their recurrence coefficient is
$\widetilde\lambda_n=\lambda_{2n-1}\lambda_{2n}=c_{2n}c_{2n+1}$ $(n\ge1)$.  With the squared
monic norms $N_0=\mu_0=c_1$, $N_n=\widetilde\lambda_nN_{n-1}$, the Gram determinant identity
gives $\det(\mu_{2(i+j)})_{0\le i,j<k}=\prod_{j<k}N_j$, which is
\eqref{eq:Hproduct-general}.  The left side is a polynomial in $\b$ and the right side a
rational function of $\b$; they agree for $\b>0$, hence identically, at every $\b$ where
the Hankel determinants in the denominators do not vanish.  At the algebraic value $\b=-\tfrac34$ ($d=2$, $\b_1=\frac32$, $\b_2=-\frac12$) one
has $\Phi(w,-\tfrac34)=\sqrt{w^2-\tfrac14}$, with the periodic recurrence $c_1=-\tfrac18$,
$c_k=-\tfrac1{16}$ $(k\ge2)$, all finite and nonzero.  Together with \eqref{eq:brou-ck} and \eqref{eq:c29} this gives
\begin{align}
H^{(0)}_k\bigl(-\tfrac34\bigr)
 &=\Bigl(-\tfrac18\Bigr)^{k}16^{-k(k-1)},\label{eq:Hminus}\\
H^{(0)}_k\bigl(\tfrac3{16}\bigr)
 &=\Bigl(\tfrac1{32}\Bigr)^k
   \prod_{n=1}^{k-1}
   \left[\frac{(4n-1)^2(4n+1)^2}{4096}\right]^{k-n},\label{eq:HBrouncker}\\
H^{(0)}_k\bigl(\tfrac29\bigr)
 &=\Bigl(\tfrac1{27}\Bigr)^k
   \prod_{n=1}^{k-1}
   \left[\frac{(9n^2-1)^3}{2916(4n^2-1)}\right]^{k-n}.
   \label{eq:H29}
\end{align}
At $\b=-\tfrac34$ the moments are scaled Catalan numbers, whose Hankel determinant is $1$,
so only powers of two remain.

\subsection*{The limit law}
Rescale $w=2\sqrt\b\,\xi$, so that $u=1/(2\xi)$ in \eqref{eq:edgelimit}, and put
\[
\begin{aligned}
 h(\xi)&:=\xi\,G\Bigl(\frac1{2\xi}\Bigr)\\
 &=\exp\Bigl(-i\bigl[(\xi+\tfrac i2)\log(\xi+\tfrac i2)
 -(\xi-\tfrac i2)\log(\xi-\tfrac i2)\bigr]-1\Bigr)
\end{aligned}
\]
with principal logarithms.  Then $\Phi(2\sqrt\b\,\xi,\b)/(2\sqrt\b)\to h(\xi)$ as
$\b\to\infty$ for $\xi>0$.

\begin{theorem}[The limit law]\label{thm:limitlaw}
Put $u_\pm=\tfrac12\pm y$ and
\[
\begin{aligned}
 \varrho(y)&=\frac{u_+^{u_+}u_-^{u_-}\cos\pi y}{e\,\pi}\\
 &=\frac{u_+^{u_+}u_-^{u_-}}{e\,\Gam(u_+)\Gam(u_-)},
 \qquad -\tfrac12\le y\le\tfrac12 ,
\end{aligned}
\]
with $0^0=1$ and $1/\Gam(0)=0$ at $y=\pm\frac12$.
Then, for $\re\xi>0$,
\[
\begin{aligned}
 h(\xi)-\xi
 &=\int_{-1/2}^{1/2}\frac{\varrho(y)\,\dd y}{\xi-iy},\\
 \frac1{h(\xi)}
 &=\int_{-1/2}^{1/2}\frac{e\cos(\pi y)\,\dd y}
 {\pi\,u_+^{u_+}u_-^{u_-}\,(\xi-iy)}.
\end{aligned}
\]
$\int\varrho=\tfrac1{24}$, the second density has mass $1$, and
$\int y^{2j}\varrho(y)\,\dd y=(-1)^j4^{-j-1}\ell_{j+1}$.  Consequently, by Markov's theorem
\textup(see \cite{Akhiezer,Chihara}\textup),
\[
\begin{aligned}
 h(\xi)&=\xi+\cfrac{c_1^\infty}
 {\xi+\cfrac{c_2^\infty}{\xi+\cfrac{c_3^\infty}{\xi+\ddots}}},\\[1ex]
 \lim_{\b\to\infty}\frac{c_k(\b)}{4\b}&=c_k^\infty\qquad(k\ge1),
\end{aligned}
\]
where $c_1^\infty=\int\varrho=\frac1{24}$ and $c_{k+1}^\infty$ $(k\ge1)$ are the monic
recurrence coefficients of $\varrho$, and $c_k^\infty\to\tfrac1{16}$ as $k\to\infty$.
\end{theorem}

The first values are
\[
 4c_k^\infty=\tfrac16,\quad \tfrac{13}{60},\quad \tfrac{3821}{16380},\quad
 \tfrac{3005293}{12517596},\quad\ldots .
\]

\begin{proof}
For $\re\xi>0$ the function $h$ is analytic and zero-free, and it is continuous up to the
imaginary axis.  By \eqref{eq:edgeGF}, $h(\xi)=\xi+\frac1{24\xi}+O(\xi^{-3})$, uniformly for
$|\xi|\ge1$, since $G$ is analytic in $|u|<1$.  For the boundary values let $|y|<\frac12$
and approach $iy$ from the right half-plane.  Since $u_\pm>0$, the principal logarithms
satisfy $\log(iu_+)=\log u_++\frac{i\pi}{2}$ and $\log(-iu_-)=\log u_- -\frac{i\pi}{2}$, and
substitution gives
\[
 h(iy)=e^{-1}u_+^{u_+}u_-^{u_-}e^{i\pi y}.
\]
If $y>\frac12$, both arguments $i(y\pm\frac12)$ lie on the positive imaginary axis, and the
same calculation leaves the factor $e^{i\pi/2}$, so $h(iy)$ is purely imaginary; for
$y<-\frac12$ the conjugate statement holds.  So the real part of the boundary value vanishes
outside $[-\frac12,\frac12]$.

The boundary inversion and the contour argument recalled in
\S\ref{sec:prelim} now give both representations.  They are applied to $h-\xi$ and to
$1/h$, as in Theorem~\ref{thm:recip}, with small indentations at $\xi=\pm\frac i2$, where
$h$ and $1/h$ are bounded; this suffices, since $h$ is analytic on $\mathbb C$ minus the
rays $(-\infty,0]\pm\frac i2$, which meet the closed right half-plane only at $\pm\frac i2$.
The densities are $\pi^{-1}\re h(iy)=\varrho(y)$ and
$\pi^{-1}\re(1/h(iy))=\cos(\pi y)/(\pi M(y))=e\cos(\pi y)/(\pi u_+^{u_+}u_-^{u_-})$, where
$M=e^{-1}u_+^{u_+}u_-^{u_-}$.  The reflection formula
$\Gam(u_+)\Gam(u_-)=\pi/\cos\pi y$ gives the second form of $\varrho$.

Multiplying the first representation by $\xi$ and letting $\xi\to+\infty$ gives
$\int\varrho=\frac1{24}$, and the same argument for $1/h=\xi^{-1}+O(\xi^{-3})$ gives mass
$1$.  Moreover,
$h(\xi)-\xi=\sum_{n\ge1}\ell_n4^{-n}\xi^{-2n+1}$ and
$(\xi-iy)^{-1}=\sum_{k\ge0}(iy)^k\xi^{-k-1}$; the odd moments vanish by symmetry, and
comparison of the coefficients of $\xi^{-(2j+1)}$ gives
$\int y^{2j}\varrho(y)\,\dd y=(-1)^j4^{-j-1}\ell_{j+1}$.

Finally, the complete rescaled $J$-fraction is
\[
 \frac{\Phi(2\sqrt\b\,\xi,\b)}{2\sqrt\b}
 =\xi+\cfrac{c_1(\b)/(4\b)}
 {\xi+\cfrac{c_2(\b)/(4\b)}
 {\xi+\cfrac{c_3(\b)/(4\b)}{\xi+\ddots}}}.
\]
Thus $\Phi(2\sqrt\b\,\xi,\b)/(2\sqrt\b)-\xi$ is its tail.  Since $A_{2n+2}$ has degree at
most $n+1$ in $\b$ and $[\b^{n+1}]A_{2n+2}=\ell_{n+1}$ (Theorem~\ref{thm:gf}), its moments $\mu_{2n}/(4\b)^{n+1}$ converge to
$(-1)^n4^{-n-1}\ell_{n+1}$, the moments of $\varrho$.  Each $c_k(\b)/(4\b)$ is a rational
function of finitely many of these moments, with Hankel determinants in the denominators,
and the limiting Hankel determinants are positive because $\varrho>0$ on
$(-\frac12,\frac12)$.  So these coefficients converge to $c_k^\infty$.  Since $\varrho>0$
a.e.\ on its support $[-\frac12,\frac12]$, Rakhmanov's theorem in the form of Denisov
\cite{De04} gives $\sqrt{c_k^\infty}\to\tfrac14$.
\end{proof}

The positivity of $\varrho$ also shows that
$H_k=\det(\ell_{i+j+1})_{0\le i,j<k}>0$: apart from row and column signs and the factor
$4^{k^2}$, it is the Gram determinant of $1,y^2,\ldots,y^{2k-2}$ in
$L^2(\varrho(y)\,\dd y)$.  Since $H_k$ is the coefficient of $\b^{k^2}$ in
$H_k^{(0)}(\b)$, the degree bound above is exact.

In particular \eqref{eq:Hproduct-general} with $c_k$ replaced by $4c_k^\infty$ gives
\[
 H_k=(4c_1^\infty)^k\prod_{n=1}^{k-1}\bigl(16c_{2n}^\infty c_{2n+1}^\infty\bigr)^{k-n},
\]
which reproduces $H_1,H_2,H_3$ above; up to the factor $4^{k^2}$, $H_k$ is the Hankel
transform of the moments of $\varrho$.  The convergence $c_k^\infty\to\tfrac1{16}$ is slow
($4c_8^\infty=0.24732\dots$).

\section{Concluding remarks}\label{sec:concl}
The following points of the family are explicitly reducible.  The point $\b=0$ is
trivial ($\Phi=w$), and at $\b=-\tfrac34$ ($d=2$) the function is a square root, with a
periodic fraction; for every integer $d\ge3$, i.e.\ $\b=\frac14(1-d^2)$, $\Phi$ is still
algebraic.  On the ladder there are exactly two points where the trigonometric factor
\eqref{eq:harmonics} is a single term: at $\b=\tfrac3{16}$
the recurrence involves squares and the measure is continuous Hahn; at $\b=\tfrac29$ it
involves cubes, and the weight $|\Gam(\tfrac23+i\s)|^6\cosh\pi\s$ is Wilson
$(\tfrac23,\tfrac23,\tfrac23,0)$ in $\s^2$.  The corresponding Hankel products
\eqref{eq:Hminus}--\eqref{eq:H29} are periodic, square and cube laws.  For every $\b>0$
other than $\frac3{16}$, including $\b=\frac29$, the measure is not classical in $\s$ (Theorem~\ref{thm:notclassical}), and on the
ladder beyond $m=3$ it is not Wilson in $\s^2$ (Proposition~\ref{prop:nowilson}).  The
general results nevertheless hold for every $\b>0$: the measure of $1/\Phi$ carries the
same coefficients (Theorem~\ref{thm:recip}), the coefficients have Brouncker growth
(Theorem~\ref{thm:carrier}), and as $\b\to\infty$ they converge after rescaling to those of
the explicit limit law (Theorem~\ref{thm:limitlaw}).


\end{document}